\documentclass[a4paper,11pt]{article}
\usepackage{amsthm,amsmath,amssymb}
\usepackage{mathrsfs}
\usepackage{graphicx}
\usepackage{here}
\usepackage{xcolor}
\usepackage{braket}
\usepackage[textsize=scriptsize]{todonotes}
\newtheorem{thm}{Theorem}[section]

\newtheorem{defi}[thm]{Definition}
\newtheorem{lem}[thm]{Lemma}

\newtheorem{rem}[thm]{Remark}
\numberwithin{equation}{section}

\newcommand{\eps}{\varepsilon}

\newcommand{\bbB}{\mathbb{B}}

\newcommand\bbE{\mathbb{E}}

\newcommand{\bbN}{\mathbb{N}}
\newcommand\bbR{\mathbb{R}}
\newcommand\bbP{\mathbb{P}}
\newcommand\bbQ{\mathbb{Q}}

\newcommand{\bbX}{\mathbb{X}}

\newcommand{\mcA}{\mathcal{A}}
\newcommand{\mcB}{\mathcal{B}}

\newcommand{\mcD}{\mathcal{D}}

\newcommand{\mcF}{\mathcal{F}}

\newcommand{\mcM}{\mathcal{M}}

\newcommand{\mcN}{\mathcal{N}}
\newcommand{\mcH}{\mathcal{H}}
\newcommand{\mcP}{\mathcal{P}}

\newcommand{\mcS}{\mathcal{S}}

\newcommand{\bfB}{\mathbf{B}}

\newcommand{\bfT}{\mathbf{T}}

\newcommand{\bfX}{\mathbf{X}}

\newcommand{\tri}{|\!|\!|}

\allowdisplaybreaks

\title{Large Deviations for Fractional SDEs in the Matsuda--Mayorcas {Regime}}

\author{Peter K. Friz \and Ryoji Takano}
\date{December 2026}

\usepackage[colorlinks=true,linkcolor=blue,citecolor=blue,urlcolor=blue]{hyperref}

\begin{document}

\maketitle

\begin{abstract}
We establish a Freidlin–Wentzell type large deviation principle in the setting of the recent It\^o theory for fractional stochastic differential equations {developed by Matsuda--Perkowski (Forum Math.\ Sigma 2024) and Matsuda--Mayorcas (Ann.\ Appl.\ Probab.\ 2025)}, a theory that provides probabilistic well-posedness below the well-known regularity assumptions imposed by (rough) pathwise theories.  Specifically, we prove large deviations for multiplicative Young and rough differential equations driven by fractional Brownian motion with Hurst index $H \in (\frac{1}{3},1)$, assuming that the coefficient $\sigma$  is uniformly elliptic and belongs to $C_b^{\gamma}$ with $\gamma > \frac{1-H}{H} \vee \frac{1}{2H}$, the Matsuda{--}Mayorcas condition. This improves upon earlier results based on the Lyons continuity theorem, which require the stronger regularity condition $\sigma \in C^{\gamma}$ with $\gamma>\frac{1}{H}$. 
Our assumptions $\gamma > \frac{1-H}{H} \vee \frac{1}{2H}$ coincide with the conditions under which {pathwise uniqueness was established by Matsuda--Mayorcas}.    
\end{abstract}

\section{Introduction}
In this paper, we consider the multidimensional stochastic differential equation driven by a fractional Brownian motion with Hurst index $H \in (\frac{1}{3},1)$:
\begin{align}\label{rde}
    d X_t = \sigma (X_t)\, d B^{H}_t, \quad X_0 \in \bbR^n.
\end{align}
Here $d,n \ge 1$, and the coefficient $\sigma : \bbR^n \to L(\bbR^d,\bbR^n)$ is assumed to be sufficiently regular, with the precise conditions specified below. 
Note that we regard the equation \eqref{rde} as a Young integral equation \cite{You36} when $H \in (\frac{1}{2},1)$, and as a rough differential equation (RDE) \cite{Ly98}, driven by the canonical rough path lift of $B^H$ \cite{CQ02}, when $H \in (\frac{1}{3},\frac{1}{2}]$.

In the classical deterministic setting, it is standard to assume that $\sigma \in C^{\gamma}(\bbR^n, L(\bbR^d, \bbR^n))$ with $\gamma > \frac{1}{H}$ in order to guarantee existence and uniqueness of solutions to the equation \eqref{rde} \cite{Da08}.
Remarkably, when the driving signal is random, in particular a fractional Brownian motion $B^H$, this spatial regularity for $\sigma$ can be relaxed.
Building on the stochastic sewing lemma of L\^e \cite{Le20} and its extension to fractional stochastic calculus by Matsuda and Perkowski \cite{MP24}, Matsuda and Mayorcas \cite{MM25} proved that pathwise uniqueness persists strictly below the deterministic threshold $\frac{1}{H}$, in the spirit of the Yamada--Watanabe theory for Brownian SDEs with H\"older continuous diffusion coefficients \cite{YW71}:

\begin{thm}[{\cite[Theorem~1.1, Proposition~1.2, and Remark~1.5]{MM25}}]\label{thm:MM}
    Let $H \in (\frac{1}{3},1)$. Assume that
    \begin{align}\label{cond}
        \sigma \in C^{\gamma}(\bbR^n, L(\bbR^d, \bbR^n)), \quad \gamma > \frac{1}{2H} \vee \frac{1-H}{H},
    \end{align}
    and that $\sigma \sigma ^\top$ is uniformly elliptic, i.e. there exists $\ell >0$ such that
\begin{align}\label{elliptic}
     \sigma(y) \sigma(y)^\top  \ge \ell \text{Id}_n, \quad y \in \bbR^n .
\end{align}
    Then equation \eqref{rde} admits a unique strong solution in the sense of the Young integral equation when $H \in (\frac{1}{2},1)$ (resp. RDE when $H \in (\frac{1}{3},\frac{1}{2}]$).
\end{thm}

By definition, the strong solution is adapted to the natural filtration of $B^H$
(see \cite[Definitions~3.4 and~4.4]{MM25}).
Moreover, its sample paths are almost surely $\alpha$-H\"older continuous for every $\alpha\in(0,H)$ by the standard Young and rough integral estimates
(see \cite[Remark~3.3 and the discussion following Definition~4.1]{MM25}).

The purpose of this paper is to establish a Freidlin--Wentzell large deviation principle (LDP) in this regime, up to an additional boundedness assumption on $\sigma$.
We study the small-noise problem
\begin{align}\label{rde:ep}
    d X^\eps_t = \eps  \sigma (X^\eps_t)\, d B^{H}_t, \quad X_0 \in \bbR^n,
\end{align}
for $\eps \in (0,1)$.
In the Young regime $H \in (\frac{1}{2},1)$, we will assume \eqref{elliptic} and
\begin{align}\label{Lip}
    \sigma \in C_b^{\gamma }(\bbR^n, L(\bbR^d, \bbR^n)), \quad \gamma > \frac{1}{2H}.
\end{align}
In the rough regime $H \in (\frac{1}{3},\frac{1}{2})$, we will assume \eqref{elliptic} and
\begin{align}\label{condition}
\sigma \in C_b^{\gamma}(\bbR^n, L(\bbR^d, \bbR^n)), \quad \gamma > \frac{1-H}{H}.
\end{align}
In both regimes this is exactly the condition \eqref{cond} of Theorem~\ref{thm:MM}, except that we additionally require $\sigma$ and its derivatives to be bounded. We exclude the Brownian case $H =\frac{1}{2}$  from our large deviation results.
Informally, our main result (Theorems~\ref{mainLDP:Young} and \ref{mainLDP:RDE}) reads as follows: under \eqref{elliptic} and \eqref{Lip} (resp.\ \eqref{condition}), the family $\{X^\eps\}_{\eps>0}$ satisfies an LDP on $C_{X_0}$ with speed $\eps^{-2}$ and good rate function
\begin{align*}
    J(x) = \inf\left\{ \frac{1}{2}\|h\|^2_{\mcH_H} : h \in \mcH_H,\ x = X_0 + \int_0^\cdot \sigma(x_r)\, dh_r \right\},
\end{align*}
where $\mcH_H$ is the Cameron--Martin space of $B^H$.
In the rough regime, the skeleton equation $x = X_0 + \int_0^\cdot \sigma(x_r)\, dh_r$ is uniquely solvable for every $h \in \mcH_H$ by deterministic Young theory, since $\mcH_H \hookrightarrow C^{q\text{-var}}$ for some $q<\gamma\wedge2$ (see Section~\ref{sec:results}). In the Young regime with $\gamma<1$, by contrast, uniqueness may fail. This is harmless for the definition of $J$: the path $x$ is fixed, and $J(x)$ is the infimum over all $h$ for which $x$ solves the skeleton equation, so no single-valued solution map $h \mapsto x$ is required. We note in passing that, by self-similarity of $B^H$, a small-noise LDP for \eqref{rde:ep} with $\eps = t^H$ is equivalent to a small-time LDP for \eqref{rde}. 

When $\sigma$ is sufficiently regular (e.g.\ $\sigma \in C^\gamma$ with $\gamma > \frac{1}{H}$), the continuity of the It\^o--Lyons map \cite{Ly98} yields an LDP for \eqref{rde:ep} for any $H \in (\frac{1}{3},1)$ via the contraction principle \cite{LQZ02,MSS06,FV07}.
For $H>\frac{1}{2}$ and $\sigma$ with (locally) H\"older continuous derivative of order greater than $\frac{1}{H}-1$, the same LDP was obtained by Budhiraja and Song \cite{BudXia20} via the weak convergence approach.
Our main interest lies in the regime $\frac{1}{2H}\vee \frac{1-H}{H} < \gamma < \frac{1}{H}$, below the Lyons threshold, where such continuity is no longer available, so that the standard argument via the contraction principle and continuity of the It\^o--Lyons map does not apply.
In the Young regime, our result accommodates nonuniqueness of the controlled equation defining the rate function.

\paragraph{Strategy of the proof.}
We use the weak convergence method of Bou\'e--Dupuis \cite{BD98} (see Lemma~\ref{var}; see also \cite{BD19}). (A possible alternative to mollify $\sigma$ would require exponentially good approximations, hence sharp moment estimates beyond those available in \cite{MM25}.) Our proof combines three ingredients.
First, tightness of the controlled processes $X^{\eps,\eta}$ follows from deterministic a priori bounds for Young and rough differential equations \cite[Theorem~10.14]{FV10}.
Second, every limit point is identified as a solution of the skeleton equation, using the stability of Young integration along Cameron--Martin paths (for $H<\frac{1}{2}$ via the variation embedding of \cite{FV06}).
Third, and this is where the stochastic theory enters, the controlled equations are well posed: by Girsanov's theorem the shifted noise is again a fractional Brownian motion, so that pathwise uniqueness follows from Theorem~\ref{thm:MM} (Lemmas~\ref{unique:Young} and \ref{unique:controlled:RDE}).
In the rough regime, uniqueness of the skeleton equation then allows us to conclude by weak convergence arguments.
In the Young regime, however, the possible nonuniqueness of the skeleton equation presents an additional difficulty in the proof of \eqref{upper}, which corresponds to the large deviation lower bound: one must recover arbitrary skeleton solutions at the appropriate asymptotic cost.
We achieve this by exploiting uniform ellipticity \eqref{elliptic} to construct a corrective Cameron--Martin control,
 combined with a change of measure and a relative entropy argument.
  This construction allows us to recover each prescribed skeleton trajectory without imposing an approximation condition involving uniquely characterised trajectories and their associated costs, such as the one in \cite{JaPa22}.
 Assuming stochastic well-posedness separately, we can further relax the regularity assumption in the Young regime and dispense with ellipticity in the rough regime (see Remark \ref{distinguish}).

\paragraph{Related literature.}
Freidlin--Wentzell-type LDPs for stochastic systems (SDE, SPDE, etc.) have been extensively studied under various settings \cite{FW12,BuDuMa08,JaPa22,ChiMar14,BaCa11,Ta25,BudXia20}. 
In \cite{BaCa11, CDD15, ChiMar14}, a small-noise LDP is proved for a class of positive diffusion processes under coefficient assumptions weaker than global Lipschitz continuity, close to the minimal regularity under which well-posedness of Brownian SDEs is available via Yamada--Watanabe-type arguments.
In \cite{Ta25}, an LDP is proved for one-dimensional SDEs driven by stochastic integrals, via a uniform exponential tightness criterion on H\"older spaces combined with minimal rough path theory, with applications to rough volatility.
On the other hand, the development of rough path theory has led to new approaches to LDP for systems amenable to rough path analysis \cite{Ina15,BaFrGaSt20, FuTa24}.
Our work contributes to the active area of stochastic modelling with fractional noise; with no claim to completeness, we mention a number of important works. 
For additive Brownian noise, a classical result on strong well-posedness for SDEs with singular drift is due to Krylov and Röckner \cite{KR05}.
For additive fractional noise, following Nualart and Ouknine \cite{NO02}, Catellier and Gubinelli \cite{CG16} showed that ODEs with irregular drift become well posed path by path, by averaging along the fBm trajectory; see \cite{Ger23,GaGe25,BLM25} for further developments. 
For multiplicative noise, regularisation of the drift under ellipticity of the diffusion coefficient was obtained in \cite{DG24,CD25}.
In all these works the irregularity lies in the drift, whereas in \cite{MM25}, and hence here, it is the diffusion coefficient $\sigma$ itself whose regularity is lowered.
Stochastic sewing has also been used for the numerical approximation of SDEs with irregular drift \cite{BDG21}.
Fractional noise also arises in averaging problems and slow--fast systems \cite{HL20,HL22,LS22}.
Yet another application area concerns quantitative finance. 
Small-time large deviations, where the fractional noise typically enters through a Volterra volatility driver, are a central tool in rough volatility modelling; see \cite{RVbook} and, e.g., \cite{FZ17,JPS18,Gul18,BFGHS19,GGG21,FGP22}.

\paragraph{Organization of the paper.}
Section~\ref{sec:results} states the main results.
Section~\ref{sec:proof} contains the proofs, for the Young regime in Section~\ref{sec:proof:Young} and for the rough regime in Section~\ref{sec:proof:RDE}.
Auxiliary lemmas are proved in Appendix~\ref{lemmass}, and the rough path terminology is recalled in Appendix~\ref{def:rough}.
\subsection*{Notation}

For $a \in \bbR^d$,  let $C_a =C_a([0,1],\bbR^d)$ be the set of all continuous functions on $[0,1]$ with a uniform topology $\|\cdot\|_\infty$ starting at $a \in \bbR^d$.
We will write $C_0 =C$.
Let $\mcB(C)$ be the Borel $\sigma$-algebra on $C$, and $\bbP$ be the Gaussian measure associated with a fractional Brownian motion with the Hurst index $H \in (\frac{1}{3},1)$. 
$\mcN$ is the set of all $\bbP$ null-sets, and let $\mcF := \mcB(C) \vee \mcN $. 
Let $\mcF_t := \sigma (w_s: 0\le s \le t) \vee \mcN$. 
In this paper, we work on the filtered probability space $(C,\mcF, \{\mcF_t\}_{t\ge0}, \bbP)$.
Let $B^H$ be a fractional Brownian motion with Hurst index $H \in (\frac{1}{3},1)$.
Let $\mathcal{H}_H$ be the Cameron--Martin space associated with $B^H$:
\begin{align*}
    \mcH_H:= \left \{h\in C : \exists \dot{h}\in L^2([0,1])\ \text{s.t.\ } h(t) = \int_0^1 k_H(t,s)\dot{h}(s) ds \right\},
\end{align*}
    where 
    \begin{align*}
    k_H(t,r)  := c_H r^{\frac{1}{2}-H}\left( \int_r^t u^{H-\frac{1}{2}} (u-r)^{H-\frac{3}{2}} du  \right) 1_{[0,t]}(r), \quad H >\frac{1}{2},
\end{align*}
and 
\begin{align*}
    k_H(t,r)  &:= c_H \Bigg ( \left( \frac{t}{r} \right)^{H-\frac{1}{2}} (t-r)^{H-\frac{1}{2}} \\
    & - \left  (H - \frac{1}{2} \right) r^{\frac{1}{2}-H}  \int_r^t u^{H-\frac{3}{2}} (u-r)^{H-\frac{1}{2}} du   \Bigg) 1_{[0,t]}(r),
\end{align*}
for $H <\frac{1}{2}$, are the kernels with respect to Volterra expression for $B^H$.

By the canonical Volterra representation of fractional Brownian motion \cite{DU99}, there exists a $d$-dimensional standard Brownian motion $W$ on $(C,\mcF,\bbP)$ such that, taking the continuous version of the stochastic integral,
\[
B_t^H=\int_0^t k_H(t,s)\,dW_s
\qquad\text{for all }t\in[0,1],\quad \mathbb P\text{-almost surely}.
\]

We denote by $K_H:L^2([0,1],\bbR^d)\to\mcH_H$ the isometry defined by
\[
(K_Hu)(t):=\int_0^t k_H(t,s)u_s ds.
\]
Moreover, for every $t\in[0,1]$,
\[
\mcF_t
=\sigma(B_s^H:0\le s\le t)\vee\mcN
=\sigma(W_s:0\le s\le t)\vee\mcN.
\]
We use this Brownian motion $W$ throughout.

For $x \in C_a$, let $x_{st} := x_t -x_s$ for $s\le t$. 
For $p \in[1,\infty)$, let 
\begin{align*}
    \|x\|_{p\textup{-var};[0,1]} := |a| + \left( \sup_{\mcP} \sum_{i=1}^N|x_{t_i}-x_{t_{i-1}}|^p\right)^{1/p},
\end{align*}
where $\mcP :=\{0=t_0<t_1<\cdots <t_N=1\}$ is a partition of $[0,1]$. 
Let $C^{0,p\textup{-var}}_a([0,1];\mathbb R^d)$ be the little $p$-variation space, i.e.
\begin{align}\label{little var}
   C^{0,p\textup{-var}}_a
   := C^{0,p\textup{-var}}_a([0,1];\mathbb R^d):=\overline{
 \{x\in C^\infty([0,1];\mathbb R^d):x_0=a\}
 }^{\,\|\cdot\|_{p\textup{-var}}}.
\end{align}
Note that $C^{0,p\textup{-var}}_0$ is a separable Banach space by Proposition 5.36 in \cite{FV10}.

For $k \in \bbN$, let $C_b^k(\mathbb R^{d_1},\mathbb R^{d_2})$  denote the space of bounded $k$-times continuously differentiable functions whose derivatives of all orders up to \(k\) are bounded.
We abbreviate $C_b^k (\bbR^{d_1},\bbR^{d_2} )$ as $C_b^k$ without further notice.
For $\gamma \in \bbR \backslash \bbN$, we let $C^\gamma_b$ denote the set
of finite functions under the norm,
\begin{align*}
    \|f\|_{\gamma\textup{-Hld}} & := \sum_{\ell \in \bbN^{d_1}, |\ell| < \lfloor \gamma \rfloor} \|\partial^\ell f\|_{L^\infty} \\
    & \quad +\sum_{\ell \in \bbN^{d_1}, |\ell| = \lfloor \gamma \rfloor} 
    \left\{  \sup_{x}|\partial^\ell f(x)| + \sup_{x \neq y} \frac{|\partial^\ell f(x)-\partial^\ell f(y)|}{|x-y|^{\gamma-\lfloor \gamma \rfloor}} \right\}.
\end{align*}
For $p \in [1,\infty)$ and $\alpha \in (0,1)$, let 
\begin{align*}
   \|X\|_{ L^{p} (C^{\alpha\textup{-Hld}})} : = \bbE[\|X\|^p_{\alpha\textup{-Hld}}]^{1/p}.
\end{align*}
\section{Results}\label{sec:results}
First, we state the results for the case where $H \in (\frac{1}{2},1)$.

\begin{thm}\label{mainLDP:Young}
    We fix $H \in (\frac{1}{2},1)$ and $p >\frac{1}{H}$.
    Assume that $\sigma$ satisfies \eqref{Lip} and \eqref{elliptic}. 
    Then the law of solution $\{X^\eps\}_{\eps>0}$ for the Young integral equation \eqref{rde:ep} satisfies the LDP on $C_{X_0}$ with speed $\eps^{-2}$ with a good rate function
    \begin{align}\label{rate function:Young}
        J_{Y}(x): = \inf\left \{ \frac{1}{2} \|h\|^2_{\mathcal{H}_H} 
        : x = X_0 + \int_0^\cdot \sigma (x_r) d h_r, \ h \in \mathcal{H}_H \right\}.
    \end{align}
\end{thm}
It is well-known that $\mcH_H \hookrightarrow C^{1\textup{-var}}$, and so the integral $\int_0^\cdot \sigma (x_r) d h_r$ in the rate function $J_Y$ is well-defined as the Riemann-Stieltjes integral. Note here that the solution to the integral equation appearing in $J_Y$ is not necessarily unique.

Next, we state the results for the case where $H \in (\frac{1}{3},\frac{1}{2})$.
\begin{thm}\label{mainLDP:RDE}
    We fix $H \in (\frac{1}{3},\frac{1}{2})$ and $p >\frac{1}{H}$.
    Assume that $\sigma$ satisfies \eqref{condition} and \eqref{elliptic}. 
    Then the law of solution $\{X^\eps\}_{\eps>0}$ for the rough differential equation \eqref{rde:ep} satisfies the LDP on $C_{X_0}$ with speed $\eps^{-2}$ with a good rate function
    \begin{align}\label{rate fucntion: RDE}
        J_R(x): = \inf\left \{ \frac{1}{2} \|h\|^2_{\mathcal{H}_H} 
        : x = X_0 + \int_0^\cdot \sigma (x_r) d h_r, \ h \in \mathcal{H}_H \right\}.
    \end{align}
\end{thm}

Note that by Corollary 1 in \cite{FV06}, $\mcH_H \hookrightarrow C^{   q\textup{-var}}$ with $\frac{1}{H +\frac{1}{2}} < q <2\wedge\gamma$. As a result, we can regard the integral equation that appeared in the definition $J_R$ as the Young integral equation.

\bigskip

\begin{rem}
    Suppose, in addition, that $n=d$. Under the uniform ellipticity assumption \eqref{elliptic}, the rate functions in \eqref{rate function:Young} and \eqref{rate fucntion: RDE} admit the following representations.
 \begin{itemize}
     \item[(i)] When $H \in (\frac{1}{2},1)$.
     \begin{align*}
       J_Y(x) = 
       \begin{cases}
       \frac{1}{2} \|K_H^{-1} \left(\int_0^\cdot \sigma(x_s)^{-1} x'_s ds \right)  \|^2_{L^2}, & 
       \begin{aligned}[c]
         & x \in \text{AC}_{X_0}, \int_0^\cdot \sigma(x_s)^{-1} x'_s ds \in \mcH_H,
        \end{aligned} \\
           \infty, & \text{otherwise.}
       \end{cases}
   \end{align*}
     where $AC_{X_0}$ is the set of all paths which are absolutely continuous and starting at $X_0$.
   \item[(ii)] When $H \in (\frac{1}{3}, \frac{1}{2})$. Under the assumption $
\frac{1}{H+1/2}<q<2\wedge\gamma$,
   \begin{align*}
       J_R(x) = 
       \begin{cases}
       \frac{1}{2} \|K_H^{-1} \left(\int_0^\cdot \sigma(x_s)^{-1}  dx_s \right)  \|^2_{L^2}, & 
       \begin{aligned}[c]
         & x \in C^{q\text{-var}}_{X_0},  \int_0^\cdot \sigma(x_s)^{-1}  dx_s \in \mcH_H,
        \end{aligned} \\
           \infty, & \text{otherwise.}
       \end{cases}
   \end{align*}
   Here, the integral against $x$ is understood in the Young sense.
 \end{itemize}
\end{rem}

\bigskip
\begin{rem}\label{distinguish}
We now distinguish the assumptions used to establish well-posedness from those required in our proofs of the LDP.
Suppose that, for each $\eps \in (0,1)$, equation \eqref{rde:ep} admits a strong solution and pathwise uniqueness holds in the sense of \cite{MM25}.
Under this assumption, the hypotheses of Theorems \ref{mainLDP:Young} and \ref{mainLDP:RDE} can be relaxed as follows.

\begin{itemize}
    \item[(i)] Let  $H \in (\frac{1}{2},1)$. 
    Assume \eqref{elliptic} and that $\sigma\in C_b^\gamma$ with
\[
\frac{1-H}{H}\vee\left(1-\frac{1}{2H}\right) <\gamma.
\]
Then the conclusion of Theorem \ref{mainLDP:Young} holds with the same rate function. The condition $\gamma> \frac{1}{2H}$ in \eqref{Lip} is imposed only to invoke the well-posedness result of \cite{MM25}. 
For the large deviation argument, it suffices to choose $p$ satisfying \eqref{relaton:gamma-p:Young}, which is possible under the above regularity assumption. In particular, when $H\in(\frac{1}{2},\frac{3}{4}]$, the condition $\gamma > \frac{1-H}{H}$ suffices.
Uniform ellipticity is explicitly used in the proof of \eqref{upper} to construct a bounded right inverse of $\sigma$.

\item[(ii)] Let $H \in (\frac{1}{3},\frac{1}{2})$.
Under assumption \eqref{condition}, the conclusion of Theorem \ref{mainLDP:RDE} holds with the same rate function \eqref{rate fucntion: RDE}, without the uniform ellipticity assumption \eqref{elliptic}. Indeed, uniform ellipticity enters the proof only through the well-posedness result of \cite{MM25}. In particular, the a priori bounds and Euler estimates used in Lemmas \ref{tight:RDE} and \ref{unique:RDE} remain valid without ellipticity.
\end{itemize}
\end{rem}

\section{Proofs of the Main Theorems}\label{sec:proof}

\subsection{Preliminaries}\label{preliminary section}
Here we establish a preliminary lemma that will be used throughout this section.
In this subsection, we allow arbitrary $H \in (0,1)$.
At first, we introduce the Bou\'{e}-Dupuis formula (cf. Theorem 9 in \cite{Le13}): for any bounded measurable function  $G: C \to \bbR$,
\begin{align*}
    -\log \bbE[\exp{\left(-G\right)}]
    = \inf_{\eta \in \mcA} \bbE\left[G(\cdot+\eta) +\frac{1}{2} \|\eta\|^2_{\mcH_H} \right],
\end{align*}
where
\begin{align*}
    \dot{\mcA} & := 
    \left \{\dot \eta : C \times[0,1] \to \bbR^d: \text{$\dot\eta$ is $(\mcF_t)_t$-adapted,\ } \bbE[\|\dot{\eta}\|^2_{L^2([0,1])}] < \infty \right\},\\
    \mcA & := \left \{ \eta : C \times[0,1] \to \bbR^d: \eta =  \int_0^{\cdot} k_H(\cdot,s) \dot\eta_sds, \quad  \dot\eta \in \dot \mcA \right \}.
\end{align*}
We localize this result in the following sense.
\begin{lem}\label{var}
Let 
\begin{align*}
    \dot\mcA_R & 
    := \{\dot\eta : C \times [0,1] \to  \bbR^d :
    \dot\eta \in \dot\mcA, \quad \|\dot\eta\|^2_{L^2([0,1])} \le R^2 \},\\
     \mcA_R 
     & := \left \{ \eta : C \times [0,1] \to  \bbR^d:
     \eta =\int_0^\cdot k_H(\cdot,s) \dot \eta_sds, \quad \dot \eta \in \dot\mcA_R  \right \},\\
      \mcA_b & := \bigcup_{R>0} \mcA_R.
\end{align*}
    
Then it holds 
  \begin{align*}
        - \eps^{2} \log \bbE \left[ \exp\left(-\frac{G}{\eps^2}\right) \right] 
        & = \inf_{\eta \in \mcA_b} \bbE \left[ G(\cdot + \frac{\eta}{\eps}) + \frac{\|\eta\|^2_{\mcH_H}}{2} \right].
    \end{align*}
\end{lem}
\begin{proof}
    See Appendix \ref{lemmass}. 
\end{proof}
\subsection{Proof of Theorem \ref{mainLDP:Young}: Young case}\label{sec:proof:Young}

In this subsection, we prove the LDP in the Young regime, i.e. $H \in (\frac{1}{2},1)$.
Throughout this subsection, we have the standing assumptions \eqref{elliptic} and  \eqref{Lip}.  In particular, $\sigma$ satisfies
\begin{align*}
    \sigma \in C_b^{\gamma }(\bbR^n, L(\bbR^d, \bbR^n)), \quad \gamma > \frac{1}{2H}.
\end{align*}
It suffices to prove the result for $\frac{1}{2H}<\gamma<1$. 
Indeed, when $\gamma \ge 1$, the bounded Lipschitz coefficient $\sigma$ belongs to $C_b^{\bar\gamma}$ for every $\bar\gamma\in(\frac{1}{2H},1)$, and the rate function is unchanged.

Throughout this subsection, we fix $ \frac{1}{H} < p < 2 $ with 
\begin{align}\label{relaton:gamma-p:Young}
    p < (1+\gamma ) 
    \wedge \left ( \frac{\gamma}{H-\frac{1}{2}} \right) 
    \wedge \left(H-\frac{1}{2} \right)^{-\frac{1}{2}}.
\end{align}
At first, we will prove that the rate function $J_Y$ is good to use the weak convergence method \cite{BD98}. 

\begin{lem}\label{goodrate}
    The rate function $J_Y$ defined by \eqref{rate function:Young} is good.
\end{lem}
\begin{proof}
    A similar proof can be found in \cite{Bi84} for the case $H=\frac{1}{2}$, but since we work in the non-Lipschitz setting,  we provide a complete proof here for the reader's convenience.
    Fix $r \in [0,\infty)$. We will show that the set
   \begin{align*}
       J_Y^{-1} ( [0,r]) := \{ x\in C_{X_0}: J_Y(x) \le r\}
   \end{align*}
   is compact in $C_{X_0}$. 
   Let $\{x(n)\}_{n \in \bbN} \subset J_Y^{-1} ( [0,r])$ be an arbitrary sequence. 
   For any $n \in\bbN$, there exists $h(n) \in \mcH_H$ such that 
   \begin{align*}
       \frac{1}{2}\|h(n)\|_{\mcH_H}^2 \le r+\frac{1}{n}, 
   \end{align*}
   and $x(n)$ solves a Riemann–Stieltjes integral equation (not necessarily unique)
   \begin{align*}
       x(n)_t= X_0 + \int_0^t \sigma(x(n)_r)dh(n)_r.
   \end{align*}
   Since the ball $\bar{B}_\mcH (0,R) := \{h\in \mcH_H : \|h\|_{\mcH_H} \le R \}$ is compact with respect to weak $\mcH_H$ topology for any $R \in (0,\infty)$ and also metrizable, there exists a subsequence $\{h(n_k)\}_k$ such that $h(n_k)$ converges weakly in $\mcH_H$. 
   Let $h(\infty) \in \mcH_H$ be the weak limit of $\{h(n_k)\}_k$. 
   Since $\mcH_H \hookrightarrow C^{\frac{1}{p} \textup{-Hld}}$ (compactly embedded), we also have  
   \begin{align*}
       h(n_k) \to h(\infty) \quad  \text{in}  \ \ C^{\frac{1}{p}\textup{-Hld}}.
   \end{align*}

   On the other hand, since all elements of $\mcH_H$ are absolutely continuous (we will write $h = \int_0^\cdot  h'_r dr$), we have that all $n \in \bbN$, 
   \begin{align*}
       |x(n)_t - x(n)_s|&  
       = \left|  \int_s^t \sigma(x(n)_r) h'(n)_r dr \right| \\
       & \le \|\sigma \|_\infty   \int_s^t  |h'(n)_r |dr 
       \le \|\sigma \|_\infty \|h(n)\|_{\mcH_H} |t-s|^H.
   \end{align*}
   Here, we use the fact
   \begin{align}\label{gereralized CS}
       \int_s^t  |h'_r |dr \le \|h\|_{\mcH_H} |t-s|^H, \quad  h \in \mcH_H,
   \end{align}
   see Lemma \ref{AC for CM: Young} in Appendix \ref{lemmass} for the proof. 
   Then one has  
   \begin{align*}
       \sup_{k}\|x(n_k)\|_{H \textup{-Hld}} 
       \le |X_0|+ \|\sigma\|_{\infty} \left( \sup_{k}\|h(n_k)\|_{\mcH_H } \right) 
       \le |X_0|+ \|\sigma\|_\infty \sqrt{2(r+1)},
   \end{align*}
   and so by the compactness argument in the H\"{o}lder space, there exists the subsequence of $\{x(n_k)\}_k$ (let us write $\{x(n_k)\}_k$ again) and $x(\infty) \in C_{X_0}^{\frac{1}{p}\textup{-Hld}}$ such that
   \begin{align*}
       x(n_k) \to x(\infty) \quad  \text{in}  \ \ C_{X_0}^{\frac{1}{p}\textup{-Hld}}.
   \end{align*}
   Let 
   \begin{align}\label{rate set}
       \mcS := \left \{(x,y) \in  C_{X_0}^{\frac{1}{p}\textup{-Hld}}\times C^{\frac{1}{p}\textup{-Hld}}
       : x_t = X_0 + \int_0^t \sigma(x_r) dy_r \right \}.
   \end{align}
   Here we regard the integral as the Young integral (this is guaranteed by \eqref{relaton:gamma-p:Young}.) 
   It is straightforward to prove that $\mcS$ is a closed set in $ C_{X_0}^{\frac{1}{p}\textup{-Hld}}\times C^{\frac{1}{p}\textup{-Hld}} $. 
   Therefore, $(x(n_k),h(n_k)) \in \mcS$ implies  $(x(\infty),h(\infty)) \in \mcS$, and we have done the proof if we prove $x (\infty) \in J_Y^{-1} ( [0,r])$.

   It is well-known that 
   \begin{align*}
      \frac{1}{2} \|h(\infty)\|_{\mcH_H}^2 
      = \frac{1}{2}\sup\{|\braket{h(\infty),\bar{h}}_{\mcH_H}|^2 : \bar{h} \in \mcH_H, \|\bar{h}\|_{\mcH_H}=1 \}.
   \end{align*}
   By using this expression, one can prove that $\|\cdot\|^2_{\mcH_H}$ is lower-semicontinuous with respect to the weak topology on $\mcH_H$. 
   Then we have that 
   \begin{align*}
      J_Y(x(\infty)) \le \frac{1}{2} \|h(\infty)\|_{\mcH_H}^2 \le \liminf_{k \to \infty} \left( \frac{1}{2}\|h(n_k)\|_{\mcH_H}^2 \right) \le \liminf_{k \to \infty} \left( r + \frac{1}{n_k} \right) =r
       \end{align*}
       and this is  $x(\infty) \in J_Y^{-1} ( [0,r])$.
\end{proof}
    
Since $J_Y$ is a good rate function, Theorem \ref{mainLDP:Young} is proved by the following Laplace principle for $\{X^\eps\}_{\eps>0}$: for any bounded continuous function $F:C_{X_0}\to \bbR$,
\begin{align}\label{lap}
    \lim_{\eps\searrow0} - \eps^{2} \log \bbE\left[\exp{\left(-\frac{F(X^\eps)}{\eps^{2}} \right)}\right] = \inf_{x \in C_{X_0}} \{F(x) + J_Y (x)\}.
\end{align}
In the following discussion, we will prove \eqref{lap}.
By Lemma \ref{var}, we see that
    \begin{align}\label{variation:Young}
    -\eps^{2} \log \bbE\left[ \exp{\left(-\frac{F(X^\eps)}{\eps^{2}}\right)}  \right] 
    =  \inf_{\eta \in \mcA_b } \bbE \left[F(X^{\eps,\eta}) + \frac{1}{2} \|\eta\|^2_{\mcH_H} \right]
\end{align}
where $X^{\eps ,\eta}
:=\Phi^\eps \left(B^H+\eps^{-1}\eta\right)$, $\eta := K_H u$, and  $\Phi_\eps : B^H \mapsto X^\eps $. 
Also, for $\eta \in \mcA_R$ defined in subsection \ref{preliminary section}, we have $\eta \in \bar{B}_{\mcH_H}(0,R)$.
\begin{lem}\label{unique:Young}
We fix $\eps >0$ and $\eta \in \mcA_b$.
Then the stochastic process $X_t^{\eps,\eta}$ is the pathwise unique solution for the (random) Young integral equation
    \begin{align}\label{controlled eq: Young}
    X_t^{\eps,\eta} 
    = X_0 + \eps  \int_0^t \sigma (X^{\eps,\eta}_r) dB^{H}_r 
    + \int_0^t \sigma(X^{\eps,\eta}_r) d \eta_r, \quad \eta \in \mcA_b. 
\end{align}
\end{lem}
\begin{proof}
    The existence of solution is proved by the a priori bound (cf. Theorem 10.14 in \cite{FV10}, note that here we assume \eqref{relaton:gamma-p:Young} and so we can apply the theorem), so we focus on the uniqueness of \eqref{controlled eq: Young}.
    Note first that since $\mcH_H$ is isometric to $L^2([0,1])$, for $\eta \in \mcA_b$ there exists $u \in L^2([0,1])$ s.t.
    \begin{align*}
        \eta_t = \int_0^t k_H(t,s) u_sds. 
    \end{align*}
    Let $\bbQ^\eps$ be the probability measure defined as 
    \begin{align*}
        \frac{d\bbQ^\eps}{d\bbP} := \exp\left(-\frac{1}{\eps}\int_0^1u_sdW_s - \frac{1}{2 \eps^2} \int_0^1|u_s|^2ds \right).
    \end{align*}
    Then for fixed $\eps>0$, the Girsanov theorem implies that $\bbQ^\eps$ is equivalent to $\bbP$, and the process $\tilde{W}:= W + \frac{1}{\eps} \int_0^\cdot u_s ds$ is a Brownian motion under $\bbQ^\eps$. 
    Let
    \begin{align*}
       \tilde{B}^H :=  \int_0^\cdot k_H(\cdot,s)d \tilde{W}_s = B^H + \frac{1}{\eps}\eta,
    \end{align*}
    then $\tilde{B}^H$ is a fractional Brownian motion under $\bbQ^\eps$.

    Let $Y^1$ and $Y^2$ be solutions for \eqref{controlled eq: Young} in the same probability space $(\Omega,\mcF,\bbP,(\mcF_t)_{t\ge0},B^H)$, i.e. for $i \in \{1,2\}$,
    \begin{align*}
        \bbP \left (Y^{i}_t = X_0  +\eps \int_0^t \sigma (Y^{i}_r) dB^H_r
        + \int_0^t \sigma (Y^{i}_r) d\eta_r, \quad t\in [0,1]   \right) =1.
    \end{align*}
    Since $\bbQ^\eps $ is equivalent to $\bbP$, we have for $i \in \{1,2\}$ that
    \begin{align*}
        &\bbQ^\eps \left( Y^i_t = X_0+ \eps \int_0^t \sigma(Y^i_r) d \tilde{B}^H_r \right)\\
        & = \bbQ^\eps \left (Y_t^{i} = X_0  + \eps\int_0^t \sigma (Y^{i}_r) dB^H_r 
        + \int_0^t \sigma (Y^{i}_r) d\eta_r\right)  =1.
    \end{align*}
    Since $\tilde{B}^H$ is a fractional Brownian motion under $\bbQ^\eps$, Theorem 1.1 in \cite{MM25} implies that 
    \begin{align*}
        \bbQ^\eps (Y^1 =Y^2)=1.
    \end{align*}
    Since $\bbQ^\eps $ is equivalent to $\bbP$, we have the claim.
\end{proof}

For $R>0$, we consider the closed ball $\bar{B}_{\mcH_H}(0,R)$ on $\mcH_H$ equipped with the weak $\mcH_H$ topology. 
Note that the ball $\bar{B}_{\mcH_H}(0,R)$ is compact and metrizable with this weak topology. 

Although our goal is to prove the LDP in $C_{X_0}$, here we focus on tightness in $C_{X_0}^{\frac{1}{p}\textup{-Hld}}$. 
This regularity $p$ is necessary in the proof of Theorem \ref{mainLDP:Young}.

\begin{lem}\label{tight}
For fixed $R >0$, consider a family $\{\eta(\eps)\}_{\eps\in(0,1)}$ on $\mcA_R$. Then $\{(X^{\eps,\eta(\eps)}, \eta(\eps) )\}_{\eps\in(0,1)}$ is tight on $C_{X_0}^{\frac{1}{p}\textup{-Hld}} \times \bar{B}_{\mcH_H}(0,R)$.\footnote{Strictly speaking, we should introduce the little H\"{o}lder space
$ C^{0,\frac{1}{p} \text{-Hld}}([0,1],\bbR^n)
    := \{ x \in C^{\frac{1}{p}\text{-Hld}} ([0,1],\bbR^n) : \lim_{\delta\searrow0}w_{\frac{1}{p}}(\delta,x) =0 \}$
with $ w_{\frac{1}{p}}(\delta,x) := \sup_{0<|t-s|\le \delta} \frac{|x_t-x_s|}{|t-s|^{\frac{1}{p}}}$. Then $C^{0,\frac{1}{p}\text{-Hld}}([0,1],\bbR^n)$ is a separable Banach space, see \cite{Ha}. }
\end{lem}
\begin{proof}
    We fix $\eps>0$ and any $\eta (\eps) \in \mcA_R$. 
 Note that the a priori bound proved in Theorem 10.14 in \cite{FV10}, is still valid under condition \eqref{relaton:gamma-p:Young}. 
     Then we apply the a priori bound for $\frac{1}{H} <p'<p$, and it holds 
    \begin{align*}
        & \|X^{\eps,\eta(\eps)}\|_{p'\textup{-var},[s,t]} \\
        & \lesssim_{p,\gamma} \left( \eps  \|\sigma\|_{\gamma\textup{-Hld}}
         \|B^H + \eps^{-1} \eta(\eps)\|_{p'\textup{-var},[s,t]} \right) \\
        & \qquad \vee \left( \eps  \|\sigma\|_{\gamma\textup{-Hld}}
         \|B^H + \eps^{-1} \eta(\eps)\|_{p'\textup{-var},[s,t]} \right)^{p'}\\
         & \lesssim_{p', \sigma} \left\{   \left( \|B^H\|_{\frac{1}{p'}\textup{-Hld}} 
         + \| \eta(\eps)\|_{\frac{1}{p'}\textup{-Hld}} \right) \right. \\
         & \qquad \left. \vee \left( \|B^H\|_{\frac{1}{p'}\textup{-Hld}} 
         + \| \eta(\eps)\|_{\frac{1}{p'}\textup{-Hld}} \right)^{p'} \right\} |t-s|^{\frac{1}{p'}}\\
         & \le \left(1+R +\|B^H\|_{\frac{1}{p'}\textup{-Hld}}\right)^{p'} |t-s|^{\frac{1}{p'}}.
    \end{align*}
    Here we use  $C^{\frac{1}{p'}\textup{-Hld}} \hookrightarrow C^{p'\textup{-var}}$ and  $\mcH_H \hookrightarrow C^{\frac{1}{p'}\textup{-Hld}}$.
    Note that by the Kolmogorov continuity theorem, $\bbE\left [\|B^{H}\|_{\frac{1}{p'}\textup{-Hld}}^r \right] < \infty$  for any $r>0$ with $\frac{1}{p'} -\frac{1}{p}  >\frac{1}{r}$.
    Therefore, we have that for $r>0$, $0\le s\le t \le 1$ and $\eps \in (0,1)$,
    \begin{align*}
        \bbE\left[ |X^{\eps,\eta(\eps)}_{st}|^r \right]^{\frac{1}{r}} 
        & \le \bbE\left[ \|X^{\eps,\eta(\eps)}\|_{p'\text{-var,[s,t]}}^r \right]^{\frac{1}{r}} \\
        &\lesssim_{p,\sigma,\gamma} \bbE\left[  \left(1+R + \|B^H\|_{\frac{1}{p'}\textup{-Hld}}\right)^{rp'}  \right]^{\frac{1}{r}} |t-s|^{\frac{1}{p'}},
    \end{align*}
    and since $p'<p$, the Kolmogorov-type argument implies that $\{X^{\eps,\eta(\eps)}\}_{\eps>0}$ is tight on $C^{\frac{1}{p}\textup{-Hld}}_{X_0}$, which means that for any $\delta>0$, there exists a compact set $K_\delta$ on $C^{\frac{1}{p}\textup{-Hld}}_{X_0}$ such that $\bbP(X^{\eps,\eta(\eps)} \notin K_\delta) < \delta$. 
    In this situation,  $K_\delta \times \bar{B}_{\mcH_H}(0,R)$ is a compact set on $C^{\frac{1}{p}\textup{-Hld}}_{X_0}\times \bar{B}_{\mcH_H}(0,R)$, and so we have
    \begin{align*}
        \bbP((X^{\eps,\eta(\eps)}, \eta(\eps)) \notin K_\delta \times \bar{B}_{\mcH_H}(0,R)) = \bbP(X^{\eps,\eta(\eps)} \notin K_\delta) < \delta
    \end{align*}
\end{proof}


\begin{proof}[Proof of Theorem \ref{mainLDP:Young}]
Since $J_Y$ is a good rate function by Lemma \ref{goodrate}, it is sufficient to prove the Laplace principle for $\{X^\eps\}_{\eps>0}$: for any bounded continuous function $F:C_{X_0}\to \bbR$,
\begin{align*}
    \lim_{\eps\searrow0} - \eps^{2} \log \bbE\left[\exp{\left(-\frac{F(X^\eps)}{\eps^{2}} \right)}\right] = \inf_{x \in C_{X_0}} \{F(x) + J_Y (x)\}.
\end{align*}
We fix $F: C_{X_0} \to \bbR$, and show the following two inequalities:
    \begin{align}\label{upper}
        \limsup_{\eps \searrow0} - \eps^{2} \log \bbE \left[ \exp \left ( - \frac{F(X^\eps)}{\eps^{2}} \right) \right]  
        \le \inf_{x \in C_{X_0}} \{F(x) + J_Y(x)\},
    \end{align}
        \begin{align}\label{lower}
        \liminf_{\eps \searrow0} 
        - \eps^{2} \log \bbE \left[ \exp \left ( - \frac{F(X^\eps)}{\eps^{2}} \right) \right] 
        \ge \inf_{x \in C_{X_0}} \{F(x) + J_Y(x)\}.
    \end{align}

First, we will prove \eqref{upper}. 
Fix any $(x,h)\in \mcS$ with $h \in \mcH_H$.  
Let $R(z) := \sigma (z)^{\top} (\sigma(z) \sigma(z)^\top)^{-1}, z \in \bbR^n,$
and we define a Riemann integral
\begin{align*}
    k(\eps)_t := \int_0^t R(X^\eps_r) \{\sigma(x_r) - \sigma(X^\eps_r)\} dh_r.
\end{align*}
Note that this is an adapted process and $k(\eps) \in \mcH_H$ by Lemma \ref{integral wrt CM:Young}.
Since $\sigma(z)R(z) = \text{Id}_n$,
\begin{align*}
     \int_0^t \sigma(X^\eps_r) d (h+k(\eps))_r 
    &=\int_0^t \sigma(X^\eps_r) [  h'_r +R(X^\eps_r) \{ \sigma(x_r) - \sigma(X^\eps_r)\}  h'_r] dr\\
    &= \int_0^t \sigma(x_r) dh_r  = x_t - X_0.
\end{align*}

We define an adapted process 
\begin{align*}
    u(\eps) := K_H^{-1} (h + k(\eps)),
\end{align*}
The adaptedness of $u(\eps)$ follows from Proposition 4.4 in \cite{DU99}.
To use the Girsanov theorem for each $\eps>0$, we check the Novikov condition
\begin{align*}
    \bbE \left [\exp\left( \frac{1}{2\eps^2} \int_0^1 |u(\eps)_s|^2 ds \right) \right] < + \infty.
\end{align*}
Note first that since $\lambda<\frac{\gamma}{p}$, we can use the interpolation inequality $\|y\|_{\lambda \textup{-Hld}} \le \|y\|^{1-\frac{\lambda p}{\gamma}}_\infty \|y\|^{\frac{\lambda p}{\gamma}}_{\frac{\gamma}{p}\textup{-Hld}}$. 
Since $\|R(X^\eps)\{\sigma(x)-\sigma(X^\eps)\}\|_\infty \le \ell^{-\frac{1}{2}}2\|\sigma\|_{\infty}$, 
\begin{align*}
    \|R(X^\eps) \{\sigma(x) - \sigma(X^\eps)\}\|_{\lambda\textup{-Hld}}
    \lesssim_{\sigma,\ell} \|R(X^\eps) \{\sigma(x) - \sigma(X^\eps)\}\|^{\frac{\lambda p}{\gamma}}_{\frac{\gamma}{p}\textup{-Hld}} 
\end{align*}
and, we can see that for $H - \frac{1}{2}<\lambda <\frac{1}{p^2} \wedge \frac{\gamma}{p}$, 
\begin{align*}
    \|k(\eps)\|_{\mcH_H} 
    &\lesssim_{\sigma,\ell,x} \|h\|_{\mcH_H}
    \left(1 + \|B^H\|_{\frac{1}{p}\textup{-Hld}}\right)^{\lambda p^2}.
\end{align*}
Here the implicit constant may depend on the fixed skeleton pair $(x,h)$ and is uniform in $\eps$.
Then
\begin{align*}
    \|u(\eps)\|^2_{L^2}  
   & = \|h+k(\eps)\|_{\mcH_H}^2 
    \le 2 \|h\|^2_{\mcH_H} +2 \|k(\eps)\|^2_{\mcH_H} \\
    & \lesssim_{\sigma,\ell,x} 
    \|h\|_{\mcH_H}^2
    \left(1+\|B^H\|_{\frac{1}{p}\textup{-Hld}} \right)^{2\lambda p^2}\\
    & \le c_\eps^\ast + \eta \eps^2 \|B^H\|^2_{\frac{1}{p}\textup{-Hld}},
\end{align*}
for sufficiently small $\eta >0$ such that $\bbE[\exp(\eta\|B^H\|^2_{\frac{1}{p}\textup{-Hld}})]<\infty.$
In the last line, we use the fact that for $\eta >0$ and  $q = \lambda p^2 <1$, there exists $c_\eps^\ast>0$ such that
\begin{align*}
   \|h\|_{\mcH_H}^2(1+z)^{2q} \le c^\ast_\eps +\eta \eps^2 z^2, \quad z \ge 0.
\end{align*}
Then we can see that 
\begin{align*}
    \bbE\left[\exp\left( \frac{1}{2\eps^2} \int_0^1 |u(\eps)_s|^2 ds \right) \right] 
    \le \exp\left( \frac{c^\ast_\eps}{2\eps^2} \right)\bbE\left[\exp\left( \eta  \|B^H\|^2_{\frac{1}{p}\textup{-Hld}} \right) \right] < \infty
\end{align*}
and by the Girsanov theorem, $ \bar{W} := W-\frac{1}{\eps} \int_0^\cdot u(\eps)_rdr$ is a Brownian motion on the probability measure $\bar\bbQ^\eps$ defined as 
    \begin{align*}
        \frac{d\bar\bbQ^\eps}{d\bbP} := \exp\left( \frac{1}{\eps}\int_0^1u(\eps)_sdW_s - \frac{1}{2\eps^2} \int_0^1|u(\eps)_s|^2ds \right).
    \end{align*}
Then we have that $\bar{B}^H = B^H - \eps^{-1}(h+k(\eps))$ is a fractional Brownian motion on $\bar\bbQ^\eps$.
Substituting $B^H=\bar B^H+\varepsilon^{-1}(h+k(\varepsilon))$ into \eqref{rde:ep}, we obtain $\bar{\mathbb Q}^{\eps }$-almost surely, for every $t \in [0,1]$,
\[
X^\eps_t=x_t+\eps\int_0^t\sigma(X^\eps_r)\,d\bar B^H_r .
\]
Also, since
\[
\|X^\varepsilon\|_{\frac{1}{p}\textup{-Hld}}\lesssim_{x,\sigma,p,\gamma} (1+\|\bar B^H\|_{\frac{1}{p}\textup{-Hld}})^p,
\]
the Young estimate implies that for $0\le s <t \le 1$,
\begin{align}\label{convergence:Y^eps}
\begin{split}
    &|X^\eps_{st}-x_{st}|\\
    & \le \left  |\eps \int_s^t \sigma (X^\eps_r) d\bar{B}^H_r -\eps \sigma (X^\eps_s) \bar B^H_{st} \right| 
        + \left |\eps \sigma (X_s^\eps) \bar B^H_{st}\right| \\
    & \lesssim_p \eps  \|\sigma(X^\eps)\|_{\frac{\gamma}{p}\textup{-Hld}} \|\bar B^H\|_{\frac{1}{p} \textup{-Hld}} |t-s|^{\frac{\gamma+1}{p}}
    + \eps \|\sigma\|_{\infty} \|\bar B^H\|_{\frac{1}{p} \textup{-Hld}}|t-s|^{\frac{1}{p}}\\
    & \lesssim_{\sigma} \eps \left \{  \left(1+ \|\bar B^H\|_{\frac{1}{p} \textup{-Hld}} \right)^{\gamma p} \|\bar B^H\|_{\frac{1}{p} \textup{-Hld}}
    +  \|\bar B^H\|_{\frac{1}{p} \textup{-Hld}} \right \}|t-s|^{\frac{1}{p}}.
    \end{split}
\end{align}
Then we have that for sufficiently large $r \ge 1$, $X^\eps \to x $ in $L^r(C^{\frac{1}{p}\textup{-Hld}})$ as $\eps \searrow0$ under the measure $\bar \bbQ^\eps$. 
    
Next, we will show that 
\begin{align}\label{stability:u}
    \bbE_{\bar \bbQ^\eps}[\|u(\eps)\|^2_{L^2}] \to \|h\|_{\mcH_H}^2.
\end{align}
For any $\lambda >0$ with  $ H -\frac{1}{2} <   \lambda  < \frac{\gamma}{p} \wedge \frac{1}{p^2}$ (since \eqref{relaton:gamma-p:Young}, the interval is not empty), we can get
\begin{align}\label{CM embed}
    \|k(\eps)\|_{\mcH_H} \lesssim_{H,\lambda} 
     \|R(X^\eps) \{\sigma(x) - \sigma(X^\eps)\}\|_{\lambda \textup{-Hld}} \|h\|_{\mcH_H},
\end{align}
see Lemma \ref{integral wrt CM:Young} in Appendix \ref{lemmass} for the proof.
Then
\begin{align*}
    \bbE_{\bar \bbQ^\eps}[\|u(\eps) -K^{-1}_Hh \|_{L^2}^2]
    & = \bbE_{\bar \bbQ^\eps}[\|k(\eps)\|^2_{\mcH_H}] \\
    & \lesssim_{H,\lambda} \|h\|^2_{\mcH_H} 
    \bbE_{\bar \bbQ^\eps}[\|R(X^\eps) \{\sigma(x) - \sigma(X^\eps)\}\|^2_{\lambda \textup{-Hld}}],
\end{align*}
and so it is sufficient to prove that 
\begin{align*}
    \bbE_{\bar \bbQ^\eps}[\|R(X^\eps) \{\sigma(x) - \sigma(X^\eps)\}\|^2_{\lambda \textup{-Hld}}]\to 0,\quad\eps \searrow0 .
\end{align*}
By \eqref{elliptic}, $\|R(X^\eps)\|_\infty \le \ell^{-\frac{1}{2}}$ and we can see that
\begin{align*}
    \|R(X^\eps) \{\sigma(x) - \sigma(X^\eps)\}\|_\infty
    \le \ell^{-\frac{1}{2}} \|\sigma\|_{\gamma \textup{-Hld}} 
    \|X^\eps-x\|^\gamma_\infty.
\end{align*}
So, \eqref{convergence:Y^eps} implies  $\bbE_{\bar{\bbQ}^\eps}[\|R(X^\eps) \{\sigma(x) - \sigma(X^\eps)\}\|^2_\infty] \to 0$.  
Since 
\begin{align}\label{estimate: R(Y)}
\begin{split}
    & \|R(X^\eps) \{\sigma(x) - \sigma(X^\eps)\}\|_{\frac{\gamma}{p}\textup{-Hld}}\\
    & \le \|R(X^\eps)\|_{\frac{\gamma}{p}\textup{-Hld}} \|\sigma(x)-\sigma(X^\eps)\|_{\infty} 
    +\|R(X^\eps)\|_\infty \|\sigma(x)-\sigma(X^\eps)\|_{\frac{\gamma}{p}\textup{-Hld}}\\
    & \lesssim \|\sigma\|_{\infty} \ell^{-1} \|\sigma\|_{\gamma\textup{-Hld}}\|X^\eps\|^\gamma_{\frac{1}{p}\textup{-Hld}} 
    + \ell^{-\frac{1}{2}} \|\sigma\|_{\gamma\textup{-Hld}} ( \|x\|^\gamma_{\frac{1}{p}\textup{-Hld}} + \|X^\eps\|_{\frac{1}{p}\textup{-Hld}}^{\gamma} ) \\
    & \lesssim_{\sigma,\ell} \|x\|^\gamma_{\frac{1}{p}\textup{-Hld}} 
    + \|X^\eps\|^\gamma_{\frac{1}{p}\textup{-Hld}},
    \end{split}
\end{align}
the interpolation inequality of the H\"{o}lder norm implies  \eqref{stability:u}.

By \eqref{convergence:Y^eps} and \eqref{stability:u}, we have  
\begin{align*}
    \limsup_{\eps \searrow0} -\eps^{2} \log
    \bbE_{\bbP} \left [\exp \left ( -\frac{F(X^\eps)}{\eps^{2}}\right) \right] 
     & \le \limsup_{\eps \searrow0}  \left \{  \bbE_{\bar{\bbQ}^\eps}[F(X^\eps)] 
 +\eps^2D(\bar{\bbQ}^\eps\Vert\bbP) \right \} \\
  & =\limsup_{\eps \searrow0} \mathbb E_{\bar{\mathbb Q}^\varepsilon} 
\left[F(X^\varepsilon)+\tfrac12\|u(\varepsilon)\|_{L^2}^2\right]\\
    & \le  F(x)+ \frac{1}{2} \|h\|^2_{\mcH_H} .
\end{align*}
In the first line, we use the variational formula
for relative entropy 
\[
  -\varepsilon^2 \log \bbE_\bbP\!\left[e^{-\frac{G}{\eps^2}}\right]
  \le \bbE_{\bar \bbQ^\eps}[G]+\varepsilon^2 D(\bar \bbQ^\eps\mid \bbP),
\]
for a bounded measurable function $G :\Omega\to \bbR$, which is stated as Proposition 2.5 (a) in \cite{BD98}, where
\[
D(\bar\bbQ^\eps\mid \bbP):=
\begin{cases}
\displaystyle \int_\Omega \log\!\left(\frac{d\bar \bbQ^\eps}{d\bbP}\right)\,d\bar \bbQ^\eps,
& \bar\bbQ^\eps \ll \bbP,\\[6pt]
+\infty,& \bar \bbQ^\eps\not\ll \bbP.
\end{cases}
\]
In the second line, we use  the fact that for $ \bar{W} := W-\frac{1}{\eps} \int_0^\cdot u(\eps)_rdr$,
\begin{align*}
\log\frac{d\bar{\mathbb Q}^{\eps}}{d\mathbb P}
&=\frac1\eps\int_0^1u(\eps)_s d\bar W_s
  +\frac1{\varepsilon^2}\int_0^1|u(\eps)_s|^2\,ds
  -\frac1{2\varepsilon^2}\int_0^1|u(\eps)_s|^2\,ds\\
&=\frac1\varepsilon\int_0^1u(\eps)_s d\bar W_s
  +\frac1{2\varepsilon^2}\|u(\varepsilon)\|_{L^2}^2.
\end{align*}
 Taking the infimum over all such pairs yields \eqref{upper}.

Next, we will prove \eqref{lower}. 
Fix $\delta \in (0,1)$. By \eqref{suf}, there exist $R >0$ (uniformly $\eps$) and $\{\eta(\eps)\} \subset \mcA_R$ such that
\begin{align*}
    - \eps^{2} \log \bbE \left[ \exp \left ( - \frac{F(X^\eps)}{\eps^{2}} \right) \right] 
    \ge \bbE \left [ F(X^{\eps,\eta(\eps)}) + \frac{\|\eta(\eps) \|^2_{\mcH_H}}{2} \right] -2\delta 
\end{align*}
By Lemma \ref{tight}, there exists a decreasing sequence $\{\eps_k\}_k$ converging to $0$ such that
\begin{itemize}
    \item it holds 
\begin{align*} 
\liminf_{\eps \searrow0} - \eps^{2} \log \bbE \left[ \exp \left ( - \frac{F(X^\eps)}{\eps^{2}} \right) \right] 
= \lim_{k \to \infty} - \eps^{2}_k \log \bbE \left[ \exp \left ( - \frac{F(X^{\eps_k})}{\eps^{2}_k} \right) \right] 
\end{align*}
\item $(X^{\eps_k,\eta(\eps_k)}, \eta(\eps_k))$ converge in law in $C_{X_0}^{\frac{1}{p}\textup{-Hld}} \times \bar{B}_{\mcH_H}(0,R)$ as $k \to \infty$. 
\end{itemize}
Let $(x,\eta)$ be a weak limit of $(X^{\eps_k,\eta
(\eps_k)}, \eta(\eps_k))$. 
Since $(X^{\eps,\eta(\eps)},\eps B^H+\eta(\eps)) \in \mcS$, $\eps B^H \to 0$ in probability in $C^{\frac{1}{p}\textup{-Hld}}$, the Slutsky lemma implies that $(x,\eta) \in \mcS$. 

On the other hand, one can show that for any $\delta \in (0,1)$,
\begin{align}\label{appB}
     \liminf_{k \to \infty} 
     \bbE \left [ F(X^{\eps_k,\eta(\eps_k)}) + \frac{\|\eta(\eps_k) \|^2_{\mcH_H}}{2} \right] 
     \ge \bbE \left [ F(x) + \frac{\|\eta \|^2_{\mcH_H}}{2} \right]. 
\end{align}
We will check \eqref{appB} in the last paragraph. 
Therefore, since $(x,\eta) \in \mcS$, 
\begin{align*}
    & \liminf_{\eps \searrow0} - \eps^{2} \log \bbE \left[ \exp \left ( - \frac{F(X^\eps)}{\eps^{2}} \right) \right] \\
    &\quad \ge \liminf_{k\to \infty} \bbE \left [ F(X^{\eps_k,\eta(\eps_k)}) + \frac{\|\eta(\eps_k)\|^2_{\mcH_H}}{2} \right] -2\delta\\
    &\quad \ge \bbE \left [ F(x) + \frac{\|\eta\|^2_{\mcH_H}}{2} \right] -2\delta\\
    &\quad \ge  \bbE[ F(x) + J_Y(x)]  -2\delta\\
    &\quad \ge \inf_{x \in C_{X_0}} \left \{  F(x) + J_Y(x)  \right\} -2\delta.
\end{align*}
Hence we conclude \eqref{lower}.

Finally, we will prove \eqref{appB}.  
By using the Skorokhod representation theorem, there exists a probability space $(\hat\Omega,\hat \mcF,\hat\bbP)$ and a random sequence $\{ (\hat X(k),\hat \eta(k))\}_k$ and $(\hat{X},\hat \eta)$ valued in $C^{\frac{1}{p}\textup{-Hld}}_{X_0} \times \bar{B}_{\mcH_H}(0,R)$ on $\hat \Omega$ such that the following holds:\footnote{As in Lemma \ref{tight}, we work in the little Hölder space.}
    \begin{itemize}
        \item $(x,\eta) 
        \overset{d}{=} (\hat{X}, \hat{\eta})$,
        \item $ (X^{\eps_k,\eta(\eps_k)}, \eta(\eps_k))
        \overset{d}{=}(\hat{X}(k), \hat{\eta}(k))$,
        \item $\lim_{k\to\infty} (\hat{X}(k), \hat{\eta}(k)) 
        = (\hat{X}, \hat{\eta})$, $\hat\bbP$-a.s.
    \end{itemize}
    Then we can use Fatou's lemma as follows:
    \begin{align*}
        \liminf_{k \to \infty} \bbE \left [ F(X^{\eps_k,\eta(\eps_k)}) + \frac{\|\eta(\eps_k) \|^2_{\mcH_H}}{2} \right] 
        & = \liminf_{k \to \infty} \hat\bbE \left [ F(\hat{X} (k)) + \frac{\|\hat{\eta}(k) \|^2_{\mcH_H}}{2} \right] \\
        & \ge \hat\bbE \left [ \liminf_{k \to \infty} \left \{  F(\hat{X} (k)) + \frac{\|\hat{\eta}(k) \|^2_{\mcH_H}}{2} \right \} \right] \\
        & \ge \hat\bbE \left [  F(\hat{X} ) + \frac{\|\hat{\eta} \|^2_{\mcH_H}}{2} \right] \\
     & = \bbE \left [ F(x) + \frac{\|\eta\|^2_{\mcH_H}}{2} \right]. 
    \end{align*}
    Here $\hat\bbE$ is the expectation with respect to $\hat \bbP$. This is \eqref{appB}.
\end{proof}



\subsection{Proof of Theorem \ref{mainLDP:RDE}: rough case}\label{sec:proof:RDE}

In this subsection, we prove the LDP in the rough regime, i.e. $H \in (\frac{1}{3},\frac{1}{2})$.
Here, we have the standing assumptions \eqref{elliptic} and  \eqref{condition}. 	In particular, $\sigma$ satisfies
\begin{align*}
\sigma \in C_b^{\gamma}(\bbR^n, L(\bbR^d, \bbR^n)), \quad 
\gamma >  \frac{1-H}{H}. 
\end{align*}
It suffices to prove Theorem \ref{mainLDP:RDE} for $\frac{1-H}{H}<\gamma<2$.
Indeed, if $\gamma\ge 2$, choose $\bar\gamma\in( \frac{1-H}{H},2)$, which is possible since $H>\frac{1}{3}$. 
By \eqref{condition}, $\sigma\in C_b^\gamma\subset C_b^{\bar\gamma}$. 
Applying the result with $\bar\gamma$ gives the claimed LDP for the same equation and with the same rate function $J_R$. Henceforth we assume $\gamma<2$. 

Throughout this subsection, we fix $ \frac{1}{H} < p < 3 $ with 
\begin{align}\label{relaton:gamma-p:RDE}
    p < 1+\gamma,
\end{align}
and we regard \eqref{rde} as RDEs:
\begin{align*}
    X_t = X_0 + \int_0^t \sigma(X_r) d\bfB^H_r,
\end{align*}
where $\bfB^H = (B^H,\bbB^H)$ is the canonical $p$-geometric rough path lift defined as \cite{CQ02} and we regard the integral as the rough integral. 
We also use the notation $\bfB^H = ((\bfB^H)^{(1)},(\bfB^H)^{(2)})$, which means that each $(\bfB^H)^{(i)}$ denotes the $i$-th level path of $\bfB^H$.
For the reader's convenience, the terminology of rough path theory is provided in Appendix \ref{def:rough}.

In the following, we fix $ 1 < q < 2$ with
\begin{align}\label{condition:q}
    \frac{1}{p} +\frac{1}{2} < \frac{1}{q} < H +\frac{1}{2}.
\end{align}
This condition ensures that $\beta := \frac{1}{q} -\frac{1}{2} > \frac{1}{p}$, and we use this fact in the proof of Lemma \ref{tight:RDE}.
Also, the second inequality and Corollary 1 in \cite{FV06} imply that  
\begin{align}\label{continuous embedding: RDE}
    \mcH_H \hookrightarrow C^{q\textup{-var}},\quad \text{(compact embedding)}.
\end{align}
Under \eqref{condition:q}, we automatically have the Young condition $\frac{1}{p}+\frac{1}{q} >1$.
We will use these facts through this subsection.
\begin{lem}\label{stability:RDE-skeleton}
    Fix $ h \in \mcH_H$. Let $\varphi^h$ be the unique solution to the Young integral equation
       \begin{align}\label{skeleton:RDE}
           \varphi^h_t =X_0 + \int_0^t \sigma(\varphi^h_r ) dh_r.
       \end{align}
       Then we have that if $h(n) \to h$ as $n \to \infty$ in the weak $\mcH_H$ topology, then $\varphi^{h(n)} \to \varphi^h$ as $n \to \infty$ in $C_{X_0}^{q\textup{-var}}$. 
\end{lem}
\begin{proof}
    A similar proof can be found in \cite{Bi84} for the case $H=\frac{1}{2}$, but we are now in the situation $H <\frac{1}{2}$, we provide a complete proof here for the reader's convenience.
    Note first that since $\gamma >q$, the equation \eqref{skeleton:RDE} has the unique solution by \eqref{continuous embedding: RDE}.
    Assume that $h(n) \to h$ in the weak $\mcH_H$ topology. 
    Then $\{h(n)\}_n$ is bounded and let $M := \sup_{n\in \bbN} \|h(n)\|_{\mcH_H} < \infty$. 
    First, we will prove that there exists a subsequence $\{\varphi^{h(n_k)}\}_{k\in \bbN}$ of $\{\varphi^{h(n)}\}_{n\in \bbN}$ such that $\{\varphi^{h(n_k)}\}_k$ converges to some $\psi \in C_{X_0}^{q\textup{-var}}$. 
    We use the compactness arguments on $C_{X_0}^{q\textup{-var}}$.

    To show this, we first prove that for $q' \in [1,2)$ with $ \frac{1}{H+1/2} < q' < q $, $\{\varphi^{h(n)}\}_n$ is uniformly bounded on $C_{X_0}^{q'\textup{-var}}$.
    Since $\sigma \in C^\gamma_b$ and $\gamma >1> q' -1$, Theorem 10.14 in \cite{FV10} implies that
    \begin{align*}
        \|\varphi^{h(n)}\|_{q'\textup{-var}}
        \lesssim_{q'} (1 +  \|\sigma\|_{\gamma \textup{-Hld}} \|h(n)\|_{q'\textup{-var}})^{q'}
     \lesssim(1+ \|\sigma\|_{\gamma \textup{-Hld}})^{q'} (1+ M)^{q'},
    \end{align*}
    where we use \eqref{continuous embedding: RDE} in the last inequality.
    Next, we prove that $\{\varphi^{h(n)}\}_n$ is equicontinuous. 
    For $0\le s \le t \le 1$, since $\sigma \in C^{\gamma}_b$ with $\gamma >1$ and the estimate of Riemann-Stieltjes integration again, for $\beta := \frac{1}{q'} - \frac{1}{2} >0$,
     \begin{align*}
        & |\varphi^{h(n)}_t- \varphi^{h(n)}_s| \\
        & \le |\sigma (\varphi^{h(n)}_s) (h(n)_t - h(n)_s)| 
        + \left | \int_s^t \sigma(\varphi^{h(n)}_r) dh(n)_r -\sigma (\varphi^{h(n)}_s) (h(n)_t - h(n)_s) \right|\\
        & \le \left ( \|\sigma\|_\infty  
        + c_{q'} \|\sigma (\varphi^{h(n)})\|_{q'\textup{-var},[s,t]} \right) \|h(n)\|_{q'\textup{-var},[s,t]}\\
        & \lesssim_{\sigma,q'} \left  (1  + (1 + \|\sigma\|_{\gamma \textup{-Hld}})^{q'} (1+ M)^{q'} \right) \|h(n)\|_{W^{\frac{1}{q'},2},[s,t]} |t-s|^{\beta} \\
        & \lesssim_{\sigma, M,q'} |t-s|^\beta 
    \end{align*}
    In the third and last line, we used $\mcH_H \subset W^{\frac{1}{q'},2} \subset C^{q'\textup{-var}}$, see Theorem 2,3 in \cite{FV06}.
    Since $q' <q$, the Arzela-Ascoli theorem implies that there exists a subsequence $\{\varphi^{h(n_k)}\}_k$ of $\{\varphi^{h(n)}\}_n$ such that $\{\varphi^{h(n_k)}\}_k$ converges  in $C_{X_0}^{q\textup{-var}}$. 

    Let $\psi$ be an arbitrary accumulation point for $\{\varphi^{h(n_k)}\}_k$ ($\lim_{k \to \infty}\|\varphi^{h(n_k)} - \psi \|_{q\textup{-var}} =0$). 
    If we prove that $\psi=\varphi^h$, then the uniqueness of the accumulation points implies that $\varphi^{h(n)} \to \varphi^h$ in $C_{X_0}^{q\textup{-var}}$.
    
    We fix $t \in [0,1]$.  For each $k \in \bbN$, $\varphi^{h(n_k)}_t$ solves the Young integral equation
    \begin{align*}
        \varphi^{h(n_k)}_t = X_0 + \int_0^t \sigma(\varphi^{h(n_k)}_r) dh(n_k)_r. 
    \end{align*}
On the left-hand side, $\varphi^{h(n_k)}_t$ converges to  $\psi_t$ by assumption.
Then the uniqueness of the equation implies that $\psi=\varphi^h$, if we prove 
\begin{align}\label{stab:RDE}
   \int_0^t \sigma(\varphi^{h(n_k)}_r) dh(n_k)_r \to \int_0^t \sigma(\psi_r) dh_r.
\end{align}
One can see that 
\begin{align*}
    & \left|    \int_0^t \sigma(\varphi^{h(n_k)}_r) dh(n_k)_r - \int_0^t \sigma(\psi_r) dh_r\right|\\
    & \le \left| \int_0^t \{  \sigma(\varphi^{h(n_k)}_r) -  \sigma(\psi_r) \} dh(n_k)_r\right| 
    + \left| \int_0^t \sigma(\psi_r) d (h(n_k)-h)_r\right|\\
    & \lesssim_q  \|\sigma(\varphi^{h(n_k)})- \sigma(\psi)\|_{q\textup{-var}} 
    \left ( \sup_{k}  \|h(n_k)\|_{q\textup{-var}}  \right)
    + \|\sigma(\psi)\|_{q\textup{-var}} \|h(n_k) - h \|_{q\textup{-var}},
\end{align*}
and this and \eqref{continuous embedding: RDE} imply \eqref{stab:RDE}.
\end{proof}

\begin{lem}\label{goodrate:RDE}
    The rate function $J_R$ defined by \eqref{rate fucntion: RDE} is good.
\end{lem}
\begin{proof}
   Fix $r \in [0,\infty)$. We will show that the set
   \begin{align*}
       J_R^{-1} ( [0,r]) := \{ x\in C_{X_0}: J_R(x) \le r\}
   \end{align*}
   is compact in $C_{X_0}$. Let $\{x(n)\}_n \subset J_R^{-1} ( [0,r])$ be any sequence. 
   For any $n \in\bbN$, there exists $h(n) \in \mcH_H$ such that 
   \begin{align*}
       \frac{1}{2}\|h(n)\|_{\mcH_H}^2 \le r+\frac{1}{n}, \quad x(n) = \varphi^{h(n)}.
   \end{align*}
   Here, $\varphi^{h(n)}$ is the unique solution to the Young integral equation defined by \eqref{skeleton:RDE}.
   Since the ball $\bar{B}_\mcH (0,R) := \{h\in \mcH_H : \|h\|_{\mcH_H} \le R \}$ is compact with respect to weak $\mcH_H$ topology for any $R \in (0,\infty)$ and is also metrizable, there exists a subsequence $\{h(n_k)\}_k$ such that $h(n_k)$ converges in weak $\mcH_H$ topology. 
   Let $h(\infty) \in \mcH_H$ be the weak $\mcH_H$ limit of $\{h(n_k)\}_k$ and let $x(\infty) = \varphi^{h(\infty)}$. 
   
   On the other hand, by Lemma \ref{stability:RDE-skeleton}, $\varphi^{h(n_k)} \to \varphi^{h(\infty)}$ in $C_{X_0}^{q\textup{-var}}$, and so
    \begin{align*}
        \lim_{k} \|\varphi^{h(n_k)} - \varphi^{h(\infty)}\|_{\infty} 
        = \lim_{k} \|x(n_k) - x(\infty)\|_{\infty} =0.
    \end{align*} 
     It remains to show that $x(\infty) \in J_R^{-1} ( [0,r])$.

   It is well-known that 
   \begin{align*}
      \frac{1}{2} \|h(\infty)\|_{\mcH_H}^2 
      = \frac{1}{2}\sup\{|\braket{h(\infty),\bar{h}}_{\mcH_H}|^2 : \bar{h} \in \mcH_H, \|\bar{h}\|_{\mcH_H}=1 \}.
   \end{align*}
   By this expression, one can prove that $\|\cdot\|^2_{\mcH_H}$ is lower-semicontinuous with respect to the weak topology on $\mcH_H$. 
   Therefore, we have  
   \begin{align*}
      J_R(x(\infty)) \le \frac{1}{2} \|h(\infty)\|_{\mcH_H}^2 \le \liminf_{k \to \infty} \left( \frac{1}{2}\|h(n_k)\|_{\mcH_H}^2 \right) \le \liminf_{k \to \infty} \left( r + \frac{1}{n_k} \right) =r
       \end{align*}
       and this implies  $x(\infty) \in J_R^{-1} ( [0,r])$.
\end{proof}
   
    Let $\Phi_\eps$ be the solution map, i.e. $\Phi_\eps :  \bfB^H \mapsto X^\eps$.
    By Lemma \ref{var}, we see that for any bounded continuous function $F:C_{X_0} \to \bbR$,
    \begin{align}\label{variational-rough path}
    -\eps^{2} \log \bbE\left[ \exp{\left(-\frac{F(X^\eps)}{\eps^{2}}\right)}  \right] 
    =  \inf_{\eta \in \mcA_b } \bbE \left[F(X^{\eps,\eta}) + \frac{1}{2} \|\eta\|^2_{\mcH_H} \right]
\end{align}
where $X^{\eps,\eta} := \Phi_\eps  (\bfT_{\eps^{-1}\eta} (\bfB^{H}) )  $. 
Here $\bfT_\eta$ is the translation of the rough path, see section 9.4.6 in \cite{FV10}, and we regard $\eta$ as an element in $\mcH_H $.
By \eqref{continuous embedding: RDE}, $\bfT_\eta$ is well-defined.

\begin{lem}\label{unique:controlled:RDE}
   We fix $\eps>0$ and $\eta \in \mcA_b$. 
   Then the stochastic process $X_t^{\eps,\eta}$ is the pathwise unique solution for the following (random) RDEs:
    \begin{align}\label{shift}
    X_t^{\eps,\eta} 
    = X_0 + \eps  \int_0^t \sigma (X^{\eps,\eta}_r) d\bfT_{\eps^{-1}\eta}(\bfB^{H})_r, \quad \eta \in \mcA_b. 
\end{align}
\end{lem}
\begin{proof}
   The existence of solution is proved by the a priori bound (cf. Theorem 10.14 in \cite{FV10}, note that here we assume \eqref{relaton:gamma-p:RDE} and so we can apply the theorem), so we will only discuss the uniqueness for \eqref{shift}.
   Note first that since $\mcH_H$ is isometric to $L^2([0,1])$, for any $\eta \in \mcA_b$ there exists $u \in L^2([0,1])$ s.t.
    \begin{align*}
        \eta_t = \int_0^t k_H(t,s) u_sds. 
    \end{align*}
    Let $\bbQ^\eps$ be the probability measure defined as 
    \begin{align*}
        \frac{d\bbQ^\eps}{d\bbP} := \exp\left(- \frac{1}{\eps} \int_0^1u_sdW_s - \frac{1}{2\eps^2} \int_0^1|u_s|^2ds \right).
    \end{align*}
    Then the Girsanov theorem implies that $\bbQ^\eps$ is equivalent to $\bbP$, and the process $\tilde{W}:= W + \eps^{-1}\int_0^\cdot u_s ds$ is a Brownian motion under $\bbQ^\eps$. 
    Let
    \begin{align*}
       \tilde{B}^H :=  \int_0^\cdot k_H(\cdot,s)d \tilde{W}_s = B^H +\eps^{-1} \eta,
    \end{align*}
   then $\tilde{B}^H$ is a fractional Brownian motion under $\bbQ^\eps$.

    Let $Y^1$ and $Y^2$ be solutions in the same probability space $(\Omega,\mcF,\bbP,\allowbreak(\mcF_t)_{t\ge0},\allowbreak B^H)$: for $i \in \{1,2\}$,
    \begin{align*}
        \bbP \left (Y^{i}_t = X_0 + \eps  \int_0^t \sigma (Y^{i}_r) d\bfT_{\eps^{-1}\eta}(\bfB^{H})_r, \quad t \in [0,1]   \right) =1.
    \end{align*}
    Since $\bbQ^\eps$ is equivalent to $\bbP$,
     \begin{align*}
        \bbQ^\eps \left (Y^{i}_t = X_0 + \eps  \int_0^t \sigma (Y^{i}_r) d\bfT_{\eps^{-1}\eta}(\bfB^{H})_r, \quad t \in [0,1]   \right) =1,
    \end{align*}
    and here $\bfT_{\eps^{-1}\eta}(\bfB^{H})$ is the canonical rough path lift of $\tilde{B}^H$ under $\bbQ^\eps$. 
    Hence, Theorem 1.1 in \cite{MM25} implies that the solution for \eqref{shift} is unique under $\bbQ^\eps$:
    \begin{align*}
        \bbQ^\eps(Y^1 =Y^2)=1.
    \end{align*}
    Since $\bbQ^\eps$ is equivalent to $\bbP$, we have the claim.
\end{proof}

Similarly as the above subsection, for $R>0$, we consider the closed ball $\bar{B}_{\mcH_H}(0,R)$ on $\mcH_H$ equipped with the weak $\mcH_H$ topology. 
Note that the ball $\bar{B}_{\mcH_H}(0,R)$ is compact and metrizable with this weak topology. 

Although our goal is to prove the LDP in $C_{X_0}$, here we focus on tightness in a separable space $C_{X_0}^{0,p\textup{-var}}$ defined in \eqref{little var}. 
The regularity $p$ is technically necessary later to prove Lemma \ref{unique:RDE} and also to ensure the uniqueness of the accumulation points in the proof of Theorem \ref{mainLDP:RDE}.

\begin{lem}\label{tight:RDE}
For $R >0$, let $\{\eta(\eps)\}_\eps \subset \mcA_R$. Then $\{(X^{\eps,\eta(\eps)}, \eta(\eps) )\}_\eps$ is tight on $C_{X_0}^{0,p\textup{-var}} \times \bar{B}_{\mcH_H}(0,R)$.
\end{lem}
\begin{proof}
    We fix $\frac{1}{\beta} \le p' <p$ with $\beta = \frac{1}{q}-\frac{1}{2}>0$. 
    By \eqref{condition:q}, we can choose such a $\frac{1}{\beta} \le p'$.
     Note that the a priori bound proved in Theorem 10.14 in \cite{FV10}, is still valid under condition \eqref{relaton:gamma-p:RDE}.
    So we can apply the bound here, and we see that for $\eps \in (0,1)$,
    \begin{align}\label{a priori: controlled eq: RDE}
    \begin{split}
        &\|X^{\eps,\eta(\eps)}\|_{p'\textup{-var},[s,t]} \\
        &\lesssim_{p',\gamma} ( \eps \|\sigma\|_{\gamma} \tri \bfT_{\eps^{-1}\eta(\eps)}(\bfB^{H})\tri_{p'\textup{-var},[s,t]} 
        \vee \eps^{p'}  \|\sigma\|^{p'}_{\gamma} \tri \bfT_{\eps^{-1}\eta(\eps)}(\bfB^{H})\tri^{p'}_{p'\textup{-var},[s,t]} )\\
        &\lesssim_{\sigma,p'} \left (  \|\eta(\eps)\|_{q\textup{-var},[s,t]} + \tri  \bfB^{H}\tri_{p'\textup{-var},[s,t]} \right)
        \vee \left  ( \|\eta(\eps)\|^{p'}_{q\textup{-var},[s,t]}
        + \tri  \bfB^{H}\tri^{p'}_{p'\textup{-var},[s,t]} \right) \\
        & \le (1+R+ \|\bfB^H\|_{\frac{1}{p'}\textup{-Hld}} )^{p'} |t-s|^{\frac{1}{p'}}.
        \end{split}
    \end{align}
    Here, in the last inequality, we use the inequality
    \begin{align}\label{regularity embedding:RDE}
         \|\eta(\eps)\|_{q\textup{-var},[s,t]}  
         \lesssim_{H,q} \|\eta(\eps)\|_{\mcH_H} |t-s|^\beta 
         \le R |t-s|^{\frac{1}{p'}},
    \end{align} 
    and this can be proved by the facts $\frac{1}{\beta} \le p'$, and  $\mcH_H \subset W^{\frac{1}{q},2} \subset C^{q\textup{-var}}$ proved in \cite{FV06}.
    Hence, we see that for all $r \in [1,\infty)$,
    \begin{align*}
        \bbE[|X_{st}^{\eps,\eta(\eps)}|^r] 
        \le \bbE[\|X^{\eps,\eta(\eps)}\|_{p'\textup{-var},[s,t]}^r] \lesssim_{p',\gamma,\sigma} \bbE[(R+ \|\bfB^H\|_{\frac{1}{p'}\textup{-Hld}} )^{rp'}] |t-s|^{\frac{r}{p'}}.
    \end{align*}
    So, the Kolmogorov-type argument implies that $\{X^{\eps,\eta(\eps)}\}_{\eps>0}$ is tight on $C_{X_0}^{0,p\textup{-var}}$, which means that for any $\delta>0$, there exists a compact set $K_\delta$ on $C_{X_0}^{0,p\textup{-var}}$ such that $\bbP(X^{\eps,\eta(\eps)} \notin K_\delta) < \delta$. 
    In this situation,  $K_\delta \times \bar{B}_{\mcH_H}(0,R)$ is a compact set on $C_{X_0}^{0,p\textup{-var}}\times \bar{B}_{\mcH_H}(0,R)$, and so
    \begin{align*}
        \bbP((X^{\eps,\eta(\eps)}, \eta(\eps)) \notin K_\delta \times \bar{B}_{\mcH_H}(0,R)) = \bbP(X^{\eps,\eta(\eps)} \notin K_\delta) < \delta
    \end{align*}
    so we have the claim.
\end{proof}

\begin{lem}\label{unique:RDE}
    Let $R>0$ and assume that $(X^{\eps,\eta(\eps)},\eta(\eps))$ converges to $(\hat{X},\eta)$ in law with respect to $C_{X_0}^{0,p\textup{-var}} \times \bar{B}_{\mcH}(0,R)$.
    Then $\hat{X}=\varphi^\eta$, i.e. $\hat{X}$ is the unique solution of the (random) Young integral equation
    \begin{align*}
        \hat{X}_t = X_0 + \int_0^t \sigma(\hat{X}_r) d\eta_r.
    \end{align*}
\end{lem}

\begin{proof}
Fix $t \in [0,1]$ and let $G_t:C_{X_0}^{0,p\textup{-var}}\times C^{q\textup{-var}} \to \bbR^n$ be a map defined as
\begin{align*}
    G_t(x,h) := x_t - X_0 - \int_0^t \sigma(x_r) dh_r.
\end{align*}
Since $\frac{1}{p}+\frac{1}{q}>1$ and $\gamma >q$, the integration in the definition of $G_t$ is well-defined as the Young integral.
Note that $G_t$ is a continuous mapping by the stability of the Young integral, and one can see that 
\begin{align*}
    G_t(X^{\eps,\eta(\eps)}, \eta(\eps)) = \int_0^t \eps \sigma(X^{\eps,\eta(\eps)}_r) d\bfB^H_r
\end{align*}
if the following integral is well-defined as a rough integral:
\begin{align}\label{integral}
     \int_0^t \eps \sigma(X^{\eps,\eta(\eps)}_r) d \bfB^{H}_r
\end{align}

Also, we will show the following convergence in probability:
\begin{align}\label{limit}
     \int_0^t \eps \sigma(X^{\eps,\eta(\eps)}_r) d \bfB^{H}_r \to 0, 
\end{align}
Then the continuous mapping theorem implies $G_t(\hat X,\eta) =0$. 
 Since $\sigma\in C_b^\gamma$ with $\gamma>q$, uniqueness of the Young differential equation implies that $\hat X=\phi^\eta$ almost surely.

We fix $\eps >0$. To show the integral in \eqref{integral} is well-defined, it is sufficient to prove that $(\eps \sigma(X^{\eps,\eta(\eps)}), \eps^2 \nabla \sigma (X^{\eps,\eta(\eps)}) \sigma(X^{\eps,\eta(\eps)}) ) \in \mcD^{\theta-\text{var}}_{B^{H}}$ with $\theta := \frac{p}{\gamma }\vee q$, where $\mcD^{\theta\textup{-var}}_{B^H}$ is the controlled path space defined in Definition \ref{def:controlled path space}. We will use the notation $R^{X:Z}_{st}: =X_{st} - X'_s Z_{st}$ with $(X,X') \in \mcD^{\theta \textup{-var}}_{Z}$.
Note that $\frac{1}{\theta}+\frac{1}{p}>1$, by \eqref{relaton:gamma-p:RDE} and \eqref{condition:q}.
Here, one can see that 
\begin{align}\label{convergence reason1}
\begin{split}
     & \left|\eps  \sigma (X^{\eps,\eta(\eps)})_{st} 
     - \eps^2 \nabla \sigma(X^{\eps,\eta(\eps)}_s) \sigma(X^{\eps,\eta(\eps)}_s) B^{H}_{st}   \right|\\
     & \le \left| \eps\sigma (X^{\eps,\eta(\eps)})_{st} 
     - \eps^2 \nabla \sigma(X^{\eps,\eta(\eps)}_s) \sigma(X^{\eps,\eta(\eps)}_s) (B^{H}+\eps^{-1}\eta(\eps))_{st}   \right| \\
     & \quad + |\eps^2 \nabla \sigma(X^{\eps,\eta(\eps)}_s) \sigma(X^{\eps,\eta(\eps)}_s) \eps^{-1}\eta(\eps)_{st}|\\
     & \le \|R^{\eps \sigma(X^{\eps,\eta(\eps)}); B^H+\eps^{-1}\eta(\eps)}\|_{\frac{p}{\gamma}\textup{-var},[s,t]}  +\eps \|\nabla\sigma\|_\infty \|\sigma \|_\infty \|\eta(\eps)\|_{q\textup{-var},[s,t]}.
     \end{split}
\end{align}
and 
\begin{align*}
    & |\eps^2 \nabla\sigma (X^{\eps,\eta(\eps)}_t) \sigma (X^{\eps,\eta(\eps)}_t) 
    - \eps^2 \nabla\sigma (X^{\eps,\eta(\eps)}_s) \sigma (X^{\eps,\eta(\eps)}_s) |\\
    &\le \eps^2 \Big(  | \nabla \sigma (X^{\eps,\eta(\eps)}_t) - \nabla \sigma (X^{\eps,\eta(\eps)}_s) ||\sigma (X^{\eps,\eta(\eps)}_t)| \\
    & \quad + |\nabla\sigma (X^{\eps,\eta(\eps)}_s)||\sigma (X^{\eps,\eta(\eps)}_t) -\sigma (X^{\eps,\eta(\eps)}_s)| \Big)\\
    & \le \eps^2 \Big(  \|\sigma \|_\infty \|\nabla \sigma\|_{\gamma-1} \|X^{\eps,\eta(\eps)}\|^{\gamma-1}_{p\textup{-var},[s,t]} 
    + \|\nabla \sigma \|_\infty \| \sigma\|_{\gamma} \|X^{\eps,\eta(\eps)}\|_{p\textup{-var},[s,t]} \Big).
\end{align*}
 Note that an $\eps$-uniform bound for $ \|X^{\eps,\eta(\eps)}\|_{p\textup{-var}}$ is obtained as \eqref{a priori: controlled eq: RDE}.
To get the claim, we will estimate $\|R^{\eps \sigma(X^{\eps,\eta(\eps)} ; B^H+\eps^{-1}\eta(\eps))}\|_{\frac{p}{\gamma}\textup{-var},[s,t]}$. 
One can see that   
\begin{align*}
    & \left| \eps  \sigma (X^{\eps,\eta(\eps)})_{st} - \eps^2 \nabla \sigma(X^{\eps,\eta(\eps)}_s) \sigma(X^{\eps,\eta(\eps)}_s) (B^{H}+\eps^{-1}\eta(\eps))_{st}   \right|\\
    & \le \eps  \left|   \sigma (X^{\eps,\eta(\eps)})_{st}- \nabla  \sigma (X^{\eps,\eta(\eps)}_s) X^{\eps,\eta(\eps)}_{st} \right|\\
    & \quad + \eps \left|  \nabla  \sigma (X^{\eps,\eta(\eps)}_s) \right| \left|X^{\eps,\eta(\eps)}_{st} - \eps \sigma(X^{\eps,\eta(\eps)}_s) (B^{H}+\eps^{-1}
    \eta(\eps))_{st}   \right|\\
    & \le \eps \left|\int_0^1 \{ \nabla \sigma(X^{\eps,\eta(\eps)}_s +\theta X^{\eps,\eta(\eps)}_{st} ) -\nabla \sigma(X^{\eps,\eta(\eps)}_s )   \} d\theta\right|
    |X^{\eps,\eta(\eps)}_{st}|\\
    & \quad + \eps \|\nabla \sigma  \|_\infty  \|R^{X^{\eps,\eta(\eps)};B^H +\eps^{-1}\eta(\eps)} \|_{\frac{p}{2}\textup{-var},[s,t]}\\
    & \lesssim_{\gamma} \eps \left(  \|\nabla\sigma \|_{\gamma-1} \|X^{\eps,\eta(\eps)}\|^{\gamma}_{p\textup{-var},[s,t]} +\|\nabla \sigma \|_\infty  \|R^{X^{\eps,\eta(\eps)};B^H +\eps^{-1}\eta(\eps) } \|_{\frac{p}{2}\textup{-var},[s,t]} \right).
\end{align*}
Then, we get that there exists $c>0$ uniformly $\eps>0$ such that  

\begin{align}\label{quantitative}
\begin{split}
    & \left \{ \|R^{\eps \sigma(X^{\eps,\eta(\eps)}) ;B^H +\eps^{-1}\eta(\eps)}\|_{\frac{p}{\gamma}\textup{-var}} 
    +\|\eps^2\nabla\sigma (X^{\eps,\eta(\eps)}) \sigma (X^{\eps,\eta(\eps)})\|_{\frac{p}{\gamma-1}\textup{-var}}  \right \} \\
    & \le c \eps \left(1+\|\mathbf B^H\|_{\frac1p\text{-Hld}}\right)^{p\gamma} .
    \end{split}
\end{align}

Here, we use \eqref{a priori: controlled eq: RDE} and the fact that  
\begin{align*}
   \sup_{\eps \in (0,1)} \left \{ \|R^{X^{\eps,\eta(\eps)} ;B^H +\eps^{-1}\eta(\eps)} \|_{\frac{p}{2}\textup{-var}} \right\} < \infty,
\end{align*}
but this can be obtained by Corollary 10.15 in \cite{FV10}, since for any $s<t$,
    \begin{align*}
        & T_1:= \\
        & \Big|X^{\eps,\eta(\eps)}_{st} - \eps  \sigma (X^{\eps,\eta(\eps)}_s) (B^{H} +\eps ^{-1}\eta(\eps))_{st} \\
        & \qquad -  \eps^2 \nabla \sigma (X^{\eps,\eta(\eps)}_s) \sigma (X^{\eps,\eta(\eps)}_s) (\bfT_{\eps^{-1}\eta(\eps)}(\bfB^{H}))^{(2)}_{st}\Big|\\
        & \lesssim_{p} \left(\eps \|\sigma\|_\gamma \|\bfT_{\eps^{-1}\eta(\eps)}(\bfB^{H})\|_{p\textup{-var},[s,t]} \right)^{\gamma+1}\\
        & \lesssim_{\sigma}   \left( \|\eta(\eps)\|_{q\textup{-var},[s,t]} 
        + \|\bfB^{H}\|_{p\textup{-var},[s,t]} \right)^{\gamma+1}\\
        & \le   ( R+  \|\bfB^{H}\|_{\frac{1}{p}\textup{-Hld}})^{\gamma +1} |t-s|^{\frac{2}{p}},
    \end{align*}
    where we use \eqref{regularity embedding:RDE} and $\gamma >1$.
    Then we have  
    \begin{align*}
        & \left|X^{\eps,\eta(\eps)}_{st} - \eps  \sigma (X^{\eps,\eta(\eps)}_s) (B^{H} +\eps^{-1}\eta(\eps))_{st} \right|\\
        & \le T_1+  \left| \eps^2\nabla \sigma (X^{\eps,\eta(\eps)}_s) \sigma (X^{\eps,\eta(\eps)}_s) (\bfT_{\eps^{-1}\eta(\eps)}(\bfB^{H}))^{(2)}_{st} \right|\\
        & \lesssim_{\sigma,p} (1+ R+  \|\bfB^{H}\|_{\frac{1}{p}\textup{-Hld}})^{\gamma +1} |t-s|^{\frac{2}{p}} \\
        & \qquad +\eps^{2} \|\nabla \sigma \|_{\infty} \|\sigma \|_{\infty} \|(\bfT_{\eps^{-1}\eta(\eps)}(\bfB^{H}))^{(2)}\|_{\frac{p}{2}\textup{-var},[s,t]}\\
        & \lesssim_{\sigma }(1+ R+  \|\bfB^{H}\|_{\frac{1}{p}\textup{-Hld}})^{\gamma +1} |t-s|^{\frac{2}{p}}.   
  \end{align*}
    In the last line, we use \eqref{regularity embedding:RDE}. So,
    \begin{align*}
         \|R^{X^{\eps,\eta(\eps)}; B^{H} +\eps^{-1}\eta(\eps)  }\|_{\frac{p}{2}\textup{-var}} 
         \lesssim_{p,\sigma }   (1+  R + \|\bfB^H\|_{\frac{1}{p}\textup{-Hld}})^{\gamma+1} .
    \end{align*}
  From \eqref{convergence reason1} and \eqref{quantitative}, we have
  
  \begin{align}\label{convergence reason2}
  \begin{split}
      & \left \{ \|R^{\eps \sigma(X^{\eps,\eta(\eps)}); B^H}\|_{\theta \textup{-var}} 
      +\|\eps^2\nabla\sigma (X^{\eps,\eta(\eps)}) \sigma (X^{\eps,\eta(\eps)})\|_{\frac{p}{\gamma-1}\textup{-var}}  \right \}\\
      & \le c\eps\left(1+\|\mathbf B^H\|_{\frac1p\text{-Hld}}\right)^{p\gamma}, 
        \end{split}
  \end{align}
  
  and so \eqref{integral} has been proved.

    We now prove \eqref{limit}. To show this, for $\bfB^H =(B^H,\bbB^H)$, we decompose it as
    \begin{align*}
         \left| \int_0^t \eps  \sigma (X^{\eps,\eta(\eps)}_r) d\bfB_r^{H}\right|
        & \le \Big| \int_0^t \eps  \sigma (X^{\eps,\eta(\eps)}_r) d\bfB_r^{H}
        - \eps \sigma (X_0)B^{H}_t \\
        & \qquad - \eps^2\nabla\sigma (X_0) \sigma(X_0)\bbB^{H}_{0t}  \Big| \\
       & \quad + \eps  \left( \|\sigma\|_\infty \|B^H\|_{\infty} + \|\nabla\sigma\|_\infty \|\sigma\|_\infty \|\bbB^H\|_{\infty} \right).
    \end{align*}
    The first term can be estimated by Theorem 4.10 in \cite{FH14} as 
    \begin{align*}
        & \left| \int_0^t \eps \sigma (X^{\eps,\eta(\eps)}_r) d\bfB_r^{H} 
        - \eps \sigma (X_0)B^{H}_t - \eps^2  \nabla\sigma (X_0) \sigma(X_0)\bbB^{H}_{0t}  \right|\\
       & \lesssim_p  \Big( \|B^H\|_{p\textup{-var}} \| R^{\eps \sigma (X^{\eps,\eta(\eps)} );B^H}\|_{\theta \textup{-var}} \\
       &\quad + \|\bbB^H\|_{\frac{p}{2}\textup{-var}} 
       \| \eps^2 \nabla \sigma(X^{\eps,\eta(\eps)})\sigma(X^{\eps,\eta(\eps)})\|_{\frac{p}{\gamma-1}\textup{-var}}  \Big).
    \end{align*}
    This term converges to $0$ by \eqref{convergence reason2}, and so we conclude \eqref{limit}.
\end{proof}

\begin{proof}[Proof of Theorem \ref{mainLDP:RDE}]
Since $J_R$ is a good rate function by Lemma \ref{goodrate:RDE}, it is sufficient to prove the Laplace principle: for any bounded continuous function $F:C_{X_0}\to \bbR$,
\begin{align*}
    \lim_{\eps\searrow0} - \eps^{2} \log \bbE\left[\exp{\left(-\frac{F(X^\eps)}{\eps^{2}} \right)}\right] 
    = \inf_{x \in C_{X_0}} \{F(x) + J_R (x)\}.
\end{align*}
We fix $F:C_{X_0}\to \bbR$ and we will show the following two inequalities:
    \begin{align}\label{upper:RDE}
        \limsup_{\eps \searrow0} - \eps^{2} \log \bbE \left[ \exp \left ( - \frac{F(X^\eps)}{\eps^{2}} \right) \right]  
        \le \inf_{x \in C_{X_0}} \{F(x) + J_R(x)\},
    \end{align}
        \begin{align}\label{lower:RDE}
        \liminf_{\eps \searrow0} 
        - \eps^{2} \log \bbE \left[ \exp \left ( - \frac{F(X^\eps)}{\eps^{2}} \right) \right] 
        \ge \inf_{x \in C_{X_0}} \{F(x) + J_R(x)\}.
    \end{align}

First we prove \eqref{upper:RDE}. 
For any $\delta \in (0,1)$, there exists $x^\ast \in C_{X_0}$ such that 
\[
F(x^\ast)+ J_R(x^\ast) \le \inf_{x \in C_{X_0}} \{ F(x)+ J_R(x) \} +\delta. 
\]
By the definition of $J_R$, there exists $h \in \mcH_H$ such that $x^\ast = \varphi^h$ and $\frac{\|h\|^2_{\mcH_H}}{2} \le J_R(x^\ast) +\delta$. 
    Then we have that $h \in \bar{B}_{\mcH_H}(0,R) \subset \mcA_R$ with $R := \sqrt{2(J_{R}(x^\ast)+1)}$.
    By Lemmas \ref{tight:RDE} and \ref{unique:RDE}, one can show that $\{(X^{\eps,h},h)\}_\eps$ is tight on $C_{X_0}^{0,p\textup{-var}} \times \bar{B}_{\mcH_H}(0,R)$, and accumulation points of them are uniquely determined as $(\varphi^h,h)$, and so one can show that  $\lim_{\eps \searrow0} (X^{\eps,h},h)= (\varphi^h,h) = (x^\ast,h)$ in law.
    By using \eqref{variational-rough path}, we have that  
    \begin{align*}
        \limsup_{\eps \searrow0} - \eps^{2} \log \bbE \left[ \exp \left ( - \frac{F(X^\eps)}{\eps^{2}} \right) \right]
        & = \limsup_{\eps \searrow0} \inf_{\eta \in \mcA_b} \bbE \left [ F(X^{\eps,\eta}) + \frac{\|\eta \|^2_{\mcH_H}}{2} \right]\\
        & \le F(x^\ast) +  \frac{\|h \|^2_{\mcH_H}}{2} \\
        & \le F(x^\ast) + J_R(x^\ast) + \delta\\
        & \le \inf_{x\in C_{X_0}} \{F(x) + J_R(x) \}+ 2 \delta.
    \end{align*}
    By taking $\limsup_{\delta \searrow0}$, we have \eqref{upper:RDE}.

	Next we prove \eqref{lower:RDE}. 
Fix $\delta \in (0,1)$. By \eqref{suf}, there exists $R >0$ (uniformly $\eps$) and $\{\eta(\eps)\} \subset \mcA_R$ such that
\begin{align*}
    - \eps^{2} \log \bbE \left[ \exp \left ( - \frac{F(X^\eps)}{\eps^{2}} \right) \right] 
    \ge \bbE \left [ F(X^{\eps,\eta(\eps)}) + \frac{\|\eta(\eps) \|^2_{\mcH_H}}{2} \right] -2\delta 
\end{align*}
By Lemma \ref{tight:RDE}, there exists a decreasing sequence $\{\eps_k\}_k$ converging to $0$ such that
\begin{itemize}
    \item it holds that
\begin{align*} 
\liminf_{\eps \searrow0} - \eps^{2} \log \bbE \left[ \exp \left ( - \frac{F(X^\eps)}{\eps^{2}} \right) \right] 
= \lim_{k \to \infty} - \eps^{2}_k \log \bbE \left[ \exp \left ( - \frac{F(X^{\eps_k})}{\eps^{2}_k} \right) \right] 
\end{align*}
\item $(X^{\eps_k,\eta(\eps_k)}, \eta(\eps_k))$ converge in $C^{0,p\textup{-var}}_{X_0} \times \bar{B}_{\mcH_H}(0,R)$ in law as $k \to \infty$. 
\end{itemize}

Let $(\widehat X,\eta)$ be a random element with the limiting law, where $\eta$ takes values in $\bar B_{\mathcal H_H}(0,R)$ endowed with its weak topology. 
By Lemma \ref{unique:RDE}, $\widehat X=\varphi^\eta$  almost surely.

By using the same argument as \eqref{appB}, one can show that for any $\delta \in (0,1)$,
\begin{align*}
     \liminf_{k \to \infty} \bbE \left [ F(X^{\eps_k,\eta(\eps_k)}) + \frac{\|\eta(\eps_k) \|^2_{\mcH_H}}{2} \right] 
     \ge \bbE \left [ F(\varphi^\eta) + \frac{\|\eta \|^2_{\mcH_H}}{2} \right]. 
\end{align*} 
Therefore one can conclude that 
\begin{align*}
    \liminf_{\eps \searrow0} - \eps^{2} \log \bbE \left[ \exp \left ( - \frac{F(X^\eps)}{\eps^{2}} \right) \right] 
    &\ge \bbE \left [ F(\varphi^\eta) + \frac{\|\eta \|^2_{\mcH_H}}{2} \right] -2\delta\\
    &\ge \bbE \left [ F(\varphi^\eta) + J_R(\varphi^\eta)  \right] -2\delta\\
    &\ge \inf_{x \in C_{X_0}} \left \{  F(x) + J_R(x)  \right\} -2\delta.
\end{align*}
Hence we conclude \eqref{lower:RDE}.

\end{proof}

\appendix 

\section{Auxiliary proofs and estimates}\label{lemmass}
\subsection{Proof of Lemma \ref{var}}
In this subsection, we fix $H \in (0,1)$.
\begin{proof}[Proof of Lemma \ref{var}]
 It is sufficient to prove that for fixed $\delta \in (0,1)$ and $K > 0$, there exists $R = R(\delta,K)>0$ such that for any $\eps \in (0,1]$ and  for any bounded $\mcF$-measurable function $G:C \to \bbR$ with $\|G\|_{\infty} \le K$, 
    \begin{align}\label{suf}
        - \eps^{2} \log\bbE\left [\exp{\left (- \frac{G}{\eps^{2}} \right)} \right] 
        \ge \inf_{\eta \in \mcA_{R}} \bbE\left[ G(\cdot + \frac{\eta}{\eps} ) + \frac{\|\eta\|^2_{\mcH_H}}{2} \right] - \delta.
    \end{align}

    We will prove \eqref{suf}.
    For any $\kappa \in (0,1]$, there exists $\tilde{\eta}^{\eps,\kappa} \in \mcA$ such that
    \begin{align*}
        \|G\|_\infty 
        \ge \inf_{\eta \in \mcA} \bbE\left[ G(\cdot + \frac{\eta}{\eps} ) + \frac{\|\eta\|^2_{\mcH_H}}{2} \right] 
        \ge \bbE\left[ G(\cdot + \frac{\tilde\eta^{\eps,\kappa}}{\eps} ) + \frac{\|\tilde\eta^{\eps,\kappa}\|^2_{\mcH_H}}{2} \right] - \kappa
    \end{align*}
    and so
    \begin{align*}
        \sup_{\eps\in(0,1]} \bbE[\|\tilde\eta^{\eps,\kappa}\|^2_{\mcH_H}] \le 2(2\|G\|_\infty +1) < \infty.
    \end{align*}
    For any $R>0$, let 
    \begin{align*}
        \tau^{\eps,\kappa}_R 
        := \inf\{ t \in[0,1]: \|\dot{\tilde\eta}^{\eps,\kappa} 1_{[0,t]}\|^2_{L^2([0,1])} \ge R^2\} \wedge 1
    \end{align*}
    and 
    \begin{align*}
        \eta^{\eps,\kappa}_t := \int_0^1 k_H(t,r) \dot {\tilde{\eta}}^{\eps,\kappa}_{r} 1_{[0,\tau^{\eps,\kappa}_R]}(r) dr.
    \end{align*}
    Since $\|\eta^{\eps,\kappa}\|_{\mcH_H}\le R$, we have $\eta^{\eps, \kappa} \in \mcA_R$. 
    By $\|\eta^{\eps,\kappa}\|_{\mcH_H} \le\|\tilde \eta^{\eps,\kappa}\|_{\mcH_H} $, it also holds that
    \begin{align*}
        \bbE \left [G(\cdot+\frac{\tilde{\eta}^{\eps,\kappa}}{\eps}) + \frac{\|\tilde{\eta}^{\eps,\kappa}\|^2_{\mcH_H}}{2} \right]
         & \ge
         \bbE \left [G(\cdot+\frac{\eta^{\eps,\kappa}}{\eps}) + \frac{\|\eta^{\eps,\kappa}\|^2_{\mcH_H}}{2} \right]\\
         & \quad 
-\mathbb E\!\left[
\left|
G\!\left(\cdot+\frac{\widetilde\eta^{\varepsilon,\kappa}}{\varepsilon}\right)
-
G\!\left(\cdot+\frac{\eta^{\varepsilon,\kappa}}{\varepsilon}\right)
\right|
\right]
    \end{align*}
    Since $\{\tau^{\eps,\kappa}_R <1\} \subset \{\|\tilde\eta^{\eps,\kappa}\|^2_{\mcH_H} \ge R^2\}$, the Chebyshev inequality implies that 
    \begin{align*}
        \bbE \left [\left| G(\cdot+\frac{\tilde{\eta}^{\eps,\kappa}}{\eps}) - G(\cdot+\frac{\eta^{\eps,\kappa}}{\eps})  \right|\right] 
        & \le 2\|G\|_{\infty} \bbP(\tau^{\eps,\kappa}_R <1)\\
        & \le \frac{4\|G\|_{\infty} (2\|G\|_\infty +1)}{R^2}
    \end{align*}
    By taking $R^2 = \frac{4K(2K+1)}{\delta}$, we have that for any $\kappa \in (0,1)$,
    \begin{align*}
        \inf_{\eta\in\mcA} \bbE\left[ G(\cdot + \frac{\eta}{\eps} ) + \frac{\|\eta\|^2_{\mcH_H}}{2} \right] 
        & \ge \bbE\left[ G(\cdot + \frac{\eta^{\eps,\kappa}}{{\eps}} ) + \frac{\|\eta^{\eps,\kappa}\|^2_{\mcH_H}}{2} \right] -\kappa -\delta\\
        & \ge \inf_{\eta\in\mcA_R} \bbE\left[ G(\cdot + \frac{\eta}{\eps} ) + \frac{\|\eta\|^2_{\mcH_H}}{2} \right] - \kappa -\delta
    \end{align*}
    and so we have the claim.
\end{proof}

\subsection{Lemmas under $H \in (\frac{1}{2},1)$.}

In this subsection, we fix $H >\frac{1}{2}$.
\begin{lem}\label{AC for CM: Young}
For any $h \in \mcH_H$, $h$ is absolutely continuous, and for $0\le s<t \le 1$,
     \begin{align*}
       \int_s^t  |h'_r |dr \le \|h\|_{\mcH_H} |t-s|^H, \quad  h \in \mcH_H
   \end{align*}
\end{lem}
\begin{proof}
Note first that 
    \begin{align*}
        \|k_H(t,\cdot) - k_H(s,\cdot)\|_{L^2([0,1])} = |t-s|^H.
    \end{align*}
    Since $\partial_t k_H(t,r) \ge 0$, for any $u \in L^2([0,1])$,
    \begin{align*}
        \int_0^1 \int_0^v \partial_t k_H(v,r) |u_r| dr dv 
        &= \int_0^1 \left(\int_r^1 \partial_t k_H(v,r) dv  \right) |u_r| dr \\
        &\le \|k_H(1,\cdot)\|_{L^2([0,1])} \|u\|_{L^2([0,1])}.
    \end{align*}
    Hence, for $h_t = \int_0^t k_H(t,r) u_r dr$,
    \begin{align*}
        h_t = \int_0^t \left( \int_r^t \partial_t k_H(v,r) dv\right) u_rdr 
        = \int_0^t \left(\int_0^v \partial_t k_H(v,r) u_r dr\right)dv
    \end{align*}
    and so $h$ is absolutely continuous and 
    \begin{align*}
        h'_t = \int_0^t \partial_t k_H(t,r) u_r dr.  
     \end{align*}
     Therefore, 
     \begin{align*}
         \int_s^t |h'_r| dr 
         & \le \int_0^s \int_s^t \partial_t k_H(v,r) |u_r| dvdr + \int_s^t \int_r^t \partial_t k_H(v,r) |u_r|  dv dr\\
         & \le  \int_0^1 \{k_H(t,r) - k_H(s,r)\} |u_r| dr\\
         & \le \|k_H(t,\cdot) -k_H(s,\cdot)  \|_{L^2([0,1])} \|u\|_{L^2([0,1])} 
         = \|u\|_{L^2([0,1])}|t-s|^H
     \end{align*}
     and this is the claim. 
\end{proof}
\begin{lem}\label{integral wrt CM:Young}
   For any $ \lambda \in(0,1)$ with $\lambda > H -\frac{1}{2}$, we assume that $A:[0,1] \to \bbR^{m\times m}$ is $\lambda$-H\"{o}lder continuous in the sense that
   \begin{align*}
       \|A\|_{\lambda\textup{-Hld} } := \sup_{t \in [0,1]} \|A_t\|_{\text{op}} + \sup_{s<t} \frac{\|A_t-A_s\|_{\text{op}}}{|t-s|^{\lambda}}.  
   \end{align*}
   with $\|A\|_{op} := \sup_{v \in \bbR^m\backslash \{0\}} \frac{|Av|}{|v|}$.
   Then it holds that for $h \in \mcH_H$,
\begin{align*}
    \Big\| \int_0^\cdot A_r dh_r\Big\|_{\mcH_H}
    \lesssim_{\lambda,H}  \|A\|_{\lambda \textup{-Hld}} \|h\|_{\mcH_H},
\end{align*}
Here, $\int_0^\cdot A_r dh_r$ is defined as the Lebesgue integral $\int_0^\cdot A_r h'_r dr$.
\end{lem}

\begin{proof}
    First, we recall the fact from \cite{DU99} that 
    \begin{align*}
        \mcH_H = \{h : h_0=0, h \text{ is absolutely continuous, and } h' \in W^{H-\frac{1}{2}, 2}\},
    \end{align*}
    \begin{align*}
        \|h\|_{\mcH_H} 
        & \asymp \| h'\|_{W^{H-\frac{1}{2},2}},\\
        \|f\|^2_{W^{H-\frac{1}{2},2}} 
        &:= \int_0^1 |f_t|^2dt + \int_0^1 \int_0^1 \frac{|f_t-f_s|^2}{|t-s|^{2H}} dtds.
    \end{align*}
    First, note that for $f \in W^{H-\frac{1}{2},2}$,
    \begin{align*}
        \|Af\|_{L^2} \le \|A\|_\infty \|f\|_{L^2}.
    \end{align*}
    with $\|A\|_\infty := \sup_{t \in [0,1]} \|A_t\|_{\text{op}}$.
    Also, we have
    \begin{align*}
       |A_tf_t - A_sf_s|^2
       & \le  2 |A_t(f_t -f_s)|^2 + 2|(A_t-A_s) f_s|^2\\
       & \le 2\|A\|^2_\infty |f_t-f_s|^2 + 2\|A\|^2_{\lambda\textup{-Hld}} |t-s|^{2\lambda} |f_s|^2.
    \end{align*}
    Then
    \begin{align*}
        \int_0^1 \int_0^1 \frac{|A_tf_t-A_sf_s|^2}{|t-s|^{2H}} dtds 
        & \le 2\|A\|^2_\infty \left(\int_0^1 \int_0^1 \frac{|f_t-f_s|^2}{|t-s|^{2H}} dtds \right) \\
        & \quad + 2 \|A\|_{\lambda\textup{-Hld}}^2 \left( \int_0^1 \int_0^1 \frac{|f_s|^2}{|t-s|^{2(H-\lambda)}} dsdt \right),
    \end{align*}
    and since $\lambda > H -\frac{1}{2}$, we have
    \begin{align*}
        \int_0^1 \int_0^1 \frac{|A_tf_t-A_sf_s|^2}{|t-s|^{2H}} dtds  
        \le 2 \|A\|_\infty^2 \|f\|^2_{W^{H-\frac{1}{2},2}} 
        + 2\|A\|_{\lambda\textup{-Hld}}^2  \|f\|^2_{L^2} c_{\lambda,H}.
    \end{align*}
    Therefore, we have
    \begin{align*}
        \Big\|\int_0^\cdot A_r h'_r dr\Big\|_{\mcH_H} 
        & \lesssim_{H}  \|A h'\|_{W^{H-\frac{1}{2},2}} 
        \lesssim_{H,\lambda} 
        \|A\|_{\lambda\textup{-Hld}} \|h'\|_{W^{H-\frac{1}{2},2}}  \\
        & \lesssim_H \|A\|_{\lambda\textup{-Hld}} \| h\|_{\mcH_H}
    \end{align*}
    and this is the claim.
\end{proof}


\section{Terminology related to the rough path theory}\label{def:rough}
{For detailed definitions and results, see \cite{FH14, FV10}.}
\begin{defi}
    Let $p \in [2,3)$, and fix a continuous path $X \in C^{p\textup{-var}}$.
    The pair of continuous paths $\bfX:=(X,\bbX)$ is called a $p$-rough path if for a partition  $\mcP :=\{0=t_0<t_1<\cdots <t_N=1\}$ on $[0,1]$,
    \begin{align*}
        \|(X,\bbX)\|_{p\textup{-var}} 
        & := \sup_{\mcP} \left \{ \left( \sum_{i=1}^N|X_{t_{i-1}t_{i}}|^p \right)^{1/p} \right\} \\
        & \quad +\sup_{\mcP} \left\{ \left( \sum_{i=1}^N|\bbX_{t_{i-1}t_{i}}|^{p/2} \right)^{2/p}  \right\}^{1/2}  < \infty.
    \end{align*}
    and for any $s\le u\le t$,
    \begin{align*}
        \bbX_{st}= \bbX_{su} + \bbX_{ut} + X_{su}\otimes X_{ut}. 
    \end{align*}
    We say that a rough path $\bfX$ is geometric if there exists 	a sequence of smooth functions $\{X_n\}_{n\in\bbN}$ such that
    \begin{align*}
        \lim_{n\to \infty} \|X-X_n\|_{p\textup{-var}} =0,\quad \text{and} \quad 
        \lim_{n\to \infty} \|\bbX-S(X_n)\|_{\frac{p}{2}\textup{-var}} =0.
    \end{align*}
    where we define $S(x)_{st}:= \int_s^t  x_{sr} \otimes d x_r$ for the  smooth path $x$.
\end{defi}
\begin{defi}\label{def:controlled path space}
    Let $p  \in [2,3)$, $ \rho \in (1,\frac{p}{p-1})$ and fix a continuous path $X\in C^{p\textup{-var}}$.
    A continuous path $Y: [0,1] \to \bbR^{d_1}$ is said to be controlled by $X$, if there exists a continuous path $Y':[0,1] \to \mcM (d_1,d_2)$ such that
    \begin{align*}
        \|(Y,Y')\|_{\mcD^{\rho\textup{-var}}_{X}}
        &:= 
        |Y'_0| + \sup_{\mcP} \left( \sum_{i=1}^N |Y'_{t_{i-1}t_i}|^{\frac{p\rho}{p-\rho}} \right)^{\frac{p-\rho}{p\rho}} \\
        & \quad  + |Y_0| + \sup_{\mcP} \left(  \sum_{i=1}^N  |Y_{t_{i-1}t_i} -Y'_{t_{i-1}}X_{t_{i-1}t_i}|^{\rho}  \right)^{1/\rho} < \infty.
    \end{align*}
    where $\mcP :=\{0=t_0<t_1<\cdots <t_N=1\}$ is a partition of $[0,1]$.
    We write $\mcD^{\rho\textup{-var}}_{X}$ for the space of all paths controlled by $X$.
    Let $R^{Y;X}_{st}:= Y_{st} - Y'_s X_{st}$.
\end{defi}

The definition of the space of controlled rough paths allows us to give meaning to the rough integral against a given path. 
For $p \in [2,3) $ and $ \rho \in (1,\frac{p}{p-1})$, let $(X,\bbX)$ be a rough path and $(Y,Y') \in \mcD^{\rho\textup{-var}}_X$.
Then one can define the rough integral
\begin{align*}
    \int_s^t Y_r dX_r := \lim_{|\mcP| \searrow 0} \sum_{i=1}^N \left\{  Y_{t_{i-1}} X_{t_{i-1}t_{i}} 
    +Y'_{t_{i-1}} \bbX_{t_{i-1}t_{i}}  \right\}
\end{align*}
with a partition $\mcP :=\{s=t_0<t_1<\cdots <t_N=t\}$ on $[s,t]$ and we have
\begin{align*}
    & \left|\int_s^t Y_r dX_r  - Y_sX_{st} - Y'_s\bbX_{st}\right|\\
    & \lesssim_{p,\rho} \|R^{Y;X}\|_{\rho\textup{-var},[s,t]} \|X\|_{p\textup{-var},[s,t]} 
    + \|Y' \|_{\frac{p\rho}{p-\rho}\textup{-var},[s,t]} \|\bbX\|_{\frac{p}{2}\textup{-var},[s,t]} .
\end{align*}

\providecommand{\etalchar}[1]{$^{#1}$}

\medskip

\noindent  P. K. Friz -- TU Berlin and WIAS Berlin  \\
{\it E-mail}: friz@math.tu-berlin.de

\medskip

\noindent   R. Takano  --  Tokyo Metropolitan University   \\
{\it E-mail}: rtakano@tmu.ac.jp 

\bigskip

{\bf \noindent Acknowledgements} The second author is supported by JSPS KAKENHI Grant Number 25KJ1763. 


\begin{thebibliography}{BFG{\etalchar{+}}20}


\bibitem[BC11]{BaCa11}
P. Baldi, L. Caramellino, General Freidlin–Wentzell Large Deviations and positive diffusions. Statistics \& Probability Letters 81.8 (2011): 1218-1229.
\url{https://doi.org/10.1016/j.spl.2011.03.020}


\bibitem[BFF{\etalchar{+}}23]{RVbook}
C. Bayer, P.K. Friz, M. Fukasawa, J. Gatheral, A. Jacquier, M. Rosenbaum (eds.), Rough Volatility. SIAM, Philadelphia, 2023. \url{https://doi.org/10.1137/1.9781611977783}

\bibitem[BFG{\etalchar{+}}20]{BaFrGaSt20}
C. Bayer, P.K. Friz, P. Gassiat, J. Martin, B. Stemper, A regularity structure for rough volatility. Mathematical Finance 30.3 (2020): 782-832.
\url{https://doi.org/10.1111/mafi.12233}

\bibitem[BFG{\etalchar{+}}19]{BFGHS19}
C. Bayer, P.K. Friz, A. Gulisashvili, B. Horvath, B. Stemper, Short-time near-the-money skew in rough fractional volatility models. Quant. Finance 19(5), 779--798, 2019.
\url{https://doi.org/10.1080/14697688.2018.1529420}

\bibitem[Bis84]{Bi84}
J. Bismut, Large Deviations and the Malliavin Calculus. Birkhäuser, Boston (1984).

\bibitem[BD98]{BD98}
M. Bou\'{e}, and P. Dupuis,  A variational representation for certain functionals of Brownian motion. Ann. Probab. 26, no. 4, 1641–1659, 1998.
\url{https://doi.org/10.1214/aop/1022855876}

\bibitem[BD19]{BD19}
A. Budhiraja, P. Dupuis, Analysis and Approximation of Rare Events: Representations and Weak Convergence Methods. Probability Theory and Stochastic Modelling 94, Springer, New York, 2019.
\url{https://doi.org/10.1007/978-1-4939-9579-0}

\bibitem[BS20]{BudXia20}
A. Budhiraja, X. Song, Large deviation principles for stochastic dynamical systems with a fractional Brownian noise. arXiv preprint \href{https://arxiv.org/abs/2006.07683}{arXiv:2006.07683} (2020). 

\bibitem[BDM08]{BuDuMa08}
A. Budhiraja, P. Dupuis, V. Maroulas, Large deviations for infinite dimensional stochastic dynamical systems, Ann. Probab. 36(4): 1390-1420, 2008.
\url{https://doi.org/10.1214/07-AOP362}


\bibitem[BDG21]{BDG21}
O. Butkovsky, K. Dareiotis, M. Gerencs\'er, Approximation of SDEs: a stochastic sewing approach. Probab. Theory Related Fields, 181, 975–1034 (2021).
\url{https://doi.org/10.1007/s00440-021-01080-2}

\bibitem[BLM25]{BLM25}
O. Butkovsky, K. L\^e, L. Mytnik, Stochastic equations with singular drift driven by fractional Brownian motion. Probab. Math. Phys. 6(3), 857–912 (2025).
\url{https://doi.org/10.2140/pmp.2025.6.857}

\bibitem[CD25]{CD25}
R. Catellier, R. Duboscq, Regularization by noise for rough differential equations driven by Gaussian rough paths. Ann. Probab. 53, 79--139, 2025. \url{https://doi.org/10.1214/24-AOP1701}

\bibitem[CG16]{CG16}
R. Catellier, M. Gubinelli, Averaging along irregular curves and regularisation of ODEs. Stochastic Process. Appl. 126(8), 2323--2366, 2016.
\url{https://doi.org/10.1016/j.spa.2016.02.002}

\bibitem[CF14]{ChiMar14}
A. Chiarini, M. Fischer, On large deviations for small noise Itô processes. Advances in Applied Probability 46.4 (2014): 1126-1147.
\url{https://doi.org/10.1239/aap/1418396246}

\bibitem[CDD15]{CDD15}
G. Conforti, S. De Marco, J. Deuschel. On small-noise equations with degenerate limiting system arising from volatility models, Large deviations and asymptotic methods in finance. Cham: Springer International Publishing, 2015. 473-505.
\url{https://doi.org/10.1007/978-3-319-11605-1_17}

\bibitem[CQ02]{CQ02}
L. Coutin, Z. Qian, Stochastic analysis, rough path analysis and fractional Brownian motions, Probability theory and related fields 122.1 (2002): 108-140.
\url{https://doi.org/10.1007/s004400100158}

\bibitem[DG24]{DG24}
K. Dareiotis, M. Gerencs\'er, Path-by-path regularisation through multiplicative noise in rough, Young, and ordinary differential equations. Ann. Probab. 52(5), 1864--1902, 2024.
\url{https://doi.org/10.1214/24-AOP1686}

\bibitem[Dav08]{Da08}
A. Davie, Differential equations driven by rough paths: an approach via discrete approximation, Applied Mathematics Research eXpress (2008), abm009.
\url{https://doi.org/10.1093/amrx/abm009}

\bibitem[D\"U99]{DU99} 
L. Decreusefond, A. \"{U}st\"{u}nel, Stochastic Analysis of the Fractional Brownian Motion, Potential Analysis 10, 177–214 (1999). \url{https://doi.org/10.1023/A:1008634027843}.

\bibitem[FZ17]{FZ17}
M. Forde, H. Zhang, Asymptotics for rough stochastic volatility models. SIAM J. Financial Math. 8(1), 114–145 (2017). \url{https://doi.org/10.1137/15M1009330}

\bibitem[FGP22]{FGP22}
P.K. Friz, P. Gassiat, P. Pigato, Short-dated smile under rough volatility: asymptotics and numerics. Quant. Finance 22(3), 463--480, 2022.
\url{https://doi.org/10.1080/14697688.2021.1999486}

\bibitem[FH14]{FH14}
P.K. Friz, M. Hairer, \emph{ A Course on Rough Paths}, Springer (2014). 
\url{https://doi.org/10.1007/978-3-319-08332-2}

\bibitem[FV06]{FV06}
P.K. Friz, N. Victoir, A variation embedding theorem and applications, Journal of Functional Analysis, 239(2), 631–637, 2006.
\url{https://doi.org/10.1016/j.jfa.2005.12.021}

\bibitem[FV07]{FV07}
P.K. Friz, N. Victoir, Large deviation principle for enhanced Gaussian processes. Ann. Inst. Henri Poincar\'e Probab. Stat. 43(6), 775--785, 2007. \url{https://doi.org/10.1016/j.anihpb.2006.11.002}

\bibitem[FV10]{FV10} 
P.K. Friz, N. Victoir, \emph{Multidimensional Stochastic Processes as Rough Paths: Theory and Applications}, 
Cambridge University Press (2010).
\url{https://doi.org/10.1017/CBO9780511845079}

\bibitem[FW12]{FW12}
M. Freidlin, A. Wentzell, Random Perturbations of Dynamical Systems, Springer, 2012.
\url{https://doi.org/10.1007/978-3-642-25847-3}

\bibitem[FT24]{FuTa24}
M. Fukasawa, R. Takano, A partial rough path space for rough volatility. Electronic Journal of Probability 29 (2024): 1-28.
\url{https://doi.org/10.1214/24-EJP1080}


\bibitem[GG25]{GaGe25}
L. Galeati, M. Gerencs\'er, Solution theory of fractional SDEs in complete subcritical regimes. Forum Math. Sigma 13, e12, 1–66 (2025). \url{https://doi.org/10.1017/fms.2024.136}

\bibitem[Ger23]{Ger23}
M. Gerencs\'er, Regularisation by regular noise. Stoch. Partial Differ. Equ. Anal. Comput. 11, 714--729, 2023.
\url{https://doi.org/10.1007/s40072-022-00242-0}

\bibitem[GGG21]{GGG21}
S. Gerhold, C. Gerstenecker, A. Gulisashvili, Large deviations for fractional volatility models with non-Gaussian volatility driver. Stochastic Process. Appl. 142, 580--600, 2021.
\url{https://doi.org/10.1016/j.spa.2021.09.010}

\bibitem[Gul18]{Gul18}
A. Gulisashvili, Large deviation principle for Volterra type fractional stochastic volatility models. SIAM J. Financial Math. 9(3), 1102–1136 (2018). \url{https://doi.org/10.1137/17M116344X}

\bibitem[HL20]{HL20}
M. Hairer, X.-M. Li, Averaging dynamics driven by fractional Brownian motion. Ann. Probab. 48(4), 1826--1860, 2020. 
\url{https://doi.org/10.1214/19-AOP1408}

\bibitem[HL22]{HL22}
M. Hairer, X.-M. Li, Generating diffusions with fractional Brownian motion. Comm. Math. Phys. 396, 91--141, 2022. 
\url{https://doi.org/10.1007/s00220-022-04462-2}

\bibitem[Ham00]{Ha}
D. Hamadouche. Invariance principles in H\"{o}lder spaces. Portugaliae Mathematica, 57(2), 127–151 (2000).

\bibitem[Ina15]{Ina15}
Y. Inahama, Large deviation principle of Freidlin-Wentzell type for pinned diffusion processes, Trans. Amer. Math. Soc. 367 (2015), 8107-8137.
\url{https://doi.org/10.1090/S0002-9947-2015-06290-4}

\bibitem[JPS18]{JPS18}
A. Jacquier, M.S. Pakkanen, H. Stone, Pathwise large deviations for the rough Bergomi model. J. Appl. Probab. 55(4), 1078--1092, 2018. \url{https://doi.org/10.1017/jpr.2018.72}

\bibitem[JP22]{JaPa22}
A. Jacquier, A. Pannier, Large and moderate deviations for stochastic Volterra systems, Stochastic Processes and their Applications 149, 142–187 (2022).
\url{https://doi.org/10.1016/j.spa.2022.03.017}

\bibitem[KR05]{KR05}
N.V. Krylov, M. R\"ockner, Strong solutions of stochastic equations with singular time dependent drift. Probab. Theory Related Fields 131, 154--196, 2005. \url{https://doi.org/10.1007/s00440-004-0361-z}

\bibitem[L\^e20]{Le20}
K. L\^e, A stochastic sewing lemma and applications. Electron. J. Probab. 25, paper no. 38, 1--55, 2020. 
\url{https://doi.org/10.1214/20-EJP442}

\bibitem[LQZ02]{LQZ02}
M. Ledoux, Z. Qian, T. Zhang, Large deviations and support theorem for diffusion processes via rough paths. Stochastic Process. Appl. 102(2), 265--283, 2002.
\url{https://doi.org/10.1016/S0304-4149(02)00176-X}

\bibitem[Leh13]{Le13}
J. Lehec, Representation formula for the entropy and functional inequalities, Annales de l'IHP Probabilités et statistiques. 49(3), 885–899 (2013).
\url{https://doi.org/10.1214/11-AIHP464}

\bibitem[LS22]{LS22}
X.-M. Li, J. Sieber, Slow-fast systems with fractional environment and dynamics. Ann. Appl. Probab. 32(5), 3964–4003 (2022). 
\url{https://doi.org/10.1214/22-AAP1779}

\bibitem[Lyo98]{Ly98}
T.J. Lyons, Differential equations driven by rough signals. Rev. Mat. Iberoam. 14(2), 215--310, 1998.
\url{https://doi.org/10.4171/RMI/240}

\bibitem[MM25]{MM25}
T. Matsuda, A. Mayorcas. Pathwise uniqueness for multiplicative Young and rough differential equations driven by fractional Brownian motion. Ann. Appl. Probab. 35(5), 3441–3489 (2025). 
\url{https://doi.org/10.1214/25-AAP2200}

\bibitem[MP24]{MP24}
T. Matsuda, N. Perkowski. An extension of the stochastic sewing lemma and applications to fractional stochastic calculus. Forum Math. Sigma 12, e52, 2024. \url{https://doi.org/10.1017/fms.2024.32}

\bibitem[MSS06]{MSS06}
A. Millet, M. Sanz-Sol\'e, Large deviations for rough paths of the fractional Brownian motion. Ann. Inst. Henri Poincar\'e Probab. Stat. 42(2), 245--271, 2006. \url{https://doi.org/10.1016/j.anihpb.2005.04.003}

\bibitem[NO02]{NO02}
D. Nualart, Y. Ouknine, Regularization of differential equations by fractional noise. Stochastic Process. Appl. 102(1), 103--116, 2002.
\url{https://doi.org/10.1016/S0304-4149(02)00155-2}

\bibitem[Tak25]{Ta25}
R. Takano, Large deviation principle for stochastic differential equations driven by stochastic integrals. SIAM Journal on Financial Mathematics 16.2 (2025): 480-515.
\url{https://doi.org/10.1137/24M1653306}

\bibitem[YW71]{YW71}
T. Yamada, S. Watanabe, On the uniqueness of solutions of stochastic differential equations. J. Math. Kyoto Univ. 11, 155--167, 1971. \url{https://doi.org/10.1215/kjm/1250523691}

\bibitem[You36]{You36}
L.C. Young, An inequality of the H\"older type, connected with Stieltjes integration. Acta Math. 67, 251--282, 1936.
\url{https://doi.org/10.1007/BF02401743}
\end{thebibliography}
\end{document}